\documentclass[11pt,a4paper]{article}
\newcommand{\mytitle}{The Logics of Logical Necessity}
\usepackage[T1]{fontenc}
\usepackage{bbm}
\usepackage{amsmath,amsthm,amssymb}
\usepackage{newtxtext,newtxmath}
\usepackage{anyfontsize}
\usepackage{microtype}
\usepackage[margin=28mm,top=22mm,bottom=26mm,headheight=14pt,headsep=3mm]{geometry}
\usepackage[indent=1.5em,skip=0.3\baselineskip plus 1pt minus 1pt]{parskip}
\usepackage{booktabs}
\usepackage{enumitem}
\setlist[enumerate]{label=(\arabic*),leftmargin=1.9em,itemsep=2pt,topsep=3pt}
\setlist[itemize]{leftmargin=1.6em,itemsep=2pt,topsep=3pt}

\usepackage{tikz}
\usetikzlibrary{arrows.meta,calc,positioning,shapes.geometric}
\definecolor{diagramblue}{rgb}{0.14,0.34,0.54}
\tikzset{
    edge/.style={-{Stealth[length=3pt]},semithick},
    point/.style={circle,fill=black,inner sep=1.65pt},
    cluster/.style={draw=diagramblue,fill=diagramblue!7,ellipse,minimum height=7mm,minimum width=15mm},
    highlight/.style={draw=diagramblue,very thick},
    every picture/.style={font=\small}
}

\usepackage[backend=biber,sorting=nyt]{biblatex}
\usepackage{xurl}
\usepackage[colorlinks=true,linkcolor=blue!45!black,citecolor=blue!45!black,urlcolor=blue!45!black]{hyperref}
\hypersetup{pdftitle={\mytitle}}

\newtheorem{theorem}{Theorem}[section]
\newtheorem{lemma}[theorem]{Lemma}

\newtheorem{corollary}[theorem]{Corollary}
\theoremstyle{definition}
\newtheorem{definition}[theorem]{Definition}
\newtheorem{example}[theorem]{Example}

\newcommand{\F}{\mathfrak{F}}

\newcommand{\C}{\mathfrak{C}}
\newcommand{\E}{\mathfrak{E}}

\newcommand{\Log}{\mathbf{Logic}}
\newcommand{\sem}[1]{\llbracket #1 \rrbracket}
\newcommand{\Lang}{\mathcal{L}}
\newcommand{\Prop}{\mathrm{Prop}}
\newcommand{\2}{\mathbbm{2}}

\usepackage{fancyhdr}
\usepackage{noindentafter}
\forcsvlist{\NoIndentAfterEnv}{definition,principle,thesis,axiom,theorem,lemma,proposition,corollary,remark,objection,reply,itemize,enumerate,equation,align,gather,multline,proof}
\title{\bfseries \mytitle}
\author{Jiaxi Feng \& Hexuan Zhang}
\date{}

\begin{document}
\maketitle
\vspace{-1.2em}

\begin{abstract}
\noindent Under McKinsey's substitutional interpretation of necessity, $\Box\varphi$ is true if and only if every uniform substitution instance of $\varphi$ is true.
Friedman asked whether there is a truth assignment on all formulas satisfying this condition when every propositional letter is true and, if so, whether it is unique.
For any values of the letters, we construct infinitely many such truth assignments. This settles the long-open uniqueness part of Friedman's Problem 42.
\end{abstract}

\section{Introduction}\label{sec:intro}
McKinsey \parencite{McKinsey1945} proposed a substitutional interpretation of necessity.
On this interpretation, $\Box\varphi$ is true if and only if every formula obtained from $\varphi$ by uniformly substituting formulas for its propositional letters is true.\footnote{For the connection with Bolzano's account of logical truth, see Bacon and Fine \parencite[\S4.1]{BaconFine2024}.}
Consider, for example, $\Box p$ and $\Box(p \vee \neg p)$.
The first is false, since we can substitute a contradiction for $p$.
The second is true, since substituting any formula $\psi$ for $p$ gives $\psi \vee \neg\psi$.

Suppose each propositional letter has been assigned a truth value.
These values and McKinsey's condition alone do \textit{not} immediately determine the truth value of every formula.
The reason is that the formulas we substitute for the letters may themselves contain the modal operator.
To decide whether $\Box(\Box p \to p)$ is true, for example, we must consider every formula $\Box\psi \to \psi$.
We may substitute $\Box p$, $\Box\Box p$, or even $\Box(\Box p \to p)$ itself for $p$.
Thus, the truth of a formula can depend on formulas of greater modal depth, and even on the formula itself.
We cannot determine truth values by recursion on formulas.

Friedman \parencite[Problem 42]{Friedman1975} asked whether an assignment making every letter true has an extension to all formulas satisfying this condition and, if so, whether it has more than one.
Prucnal \parencite[Corollary~7]{Prucnal1979} proved existence indirectly by way of a result on intermediate logics.
Fine's independent proof, presented in Bacon and Fine \parencite[Theorem~4.3.8]{BaconFine2024}, gives an extension directly for any assignment to the letters.

We can view any extension satisfying McKinsey's condition as a Kripke model.
Take the substitutions as points, let $\varphi$ hold at $\sigma$ when $\sigma\varphi$ is true, and let one substitution reach another by composition.
McKinsey's condition then becomes the usual Kripke clause for $\Box$.
This suggests going the other way.
We start by choosing a class of finite frames, and count $\Box\varphi$ as true just when $\varphi$ is valid on every frame in the class.
The truth tables then determine the truth value of every formula.

However, an assignment built this way need not satisfy McKinsey's condition.
If $\varphi$ fails in a model on one of these frames, then $\Box\varphi$ is false.
McKinsey's condition then requires a substitution turning $\varphi$ into a false formula.
To specify such a substitution, we need formulas that pick out the points of the frame.
Fine used Medvedev frames, in which each point is determined by the endpoints it can reach.
Hence, for each propositional letter in $\varphi$, the set of points where it holds in the model can be described by a formula.
Substituting each such formula for its letter yields the required substitution.

In Bacon and Fine's words, each extension determines a logic of logical necessity, namely the set of formulas $\varphi$ for which $\Box\varphi$ is true.
Although they did not settle uniqueness, they showed that every such logic lies between $\mathsf{S4MSub}$ and Medvedev's logic $\mathsf{Med}$.
They even conjectured that every extension yields $\mathsf{Med}$, or equivalently that fixing the letters determines a unique extension \parencite[Conjecture~4.3.2]{BaconFine2024}.

We show that the uniqueness conjecture fails.
Our construction starts from the following observation.
Unlike Medvedev frames, finite frames for $\mathsf{S4MSub}$ allow \textit{clusters} of mutually accessible points sharing the same successors, on which Grzegorczyk's formula can fail.
Modifying Medvedev frames to allow such clusters yields new candidate classes of finite frames.
In these frames, a point is no longer determined by the endpoints it can reach.
We must also tell which clusters it can reach and which point it is within a cluster.
We handle this using instances of Grzegorczyk's formula and propositional letters.

Our main result is that every assignment to the letters has infinitely many extensions satisfying McKinsey's condition (Theorem~\ref{thm:main}).
More precisely, we construct a sequence of such extensions whose logics form a strictly descending chain starting from $\mathsf{Med}$.
This settles the non-uniqueness part of Friedman's Problem 42.
Thus, there are infinitely many logics of logical necessity.

The paper is organized as follows.
Section~\ref{sec:frames} sets out the basic notions of proper truth assignments, Kripke frames, and bounded morphisms.
Section~\ref{sec:expandedlogic} constructs the expanded frames, introduces their logics $\mathsf{E}_k$, and explains the role of Grzegorczyk's formula.
Section~\ref{sec:proper} defines the candidate assignments and shows that whenever $\Box\varphi$ is true, every substitution instance of $\varphi$ is true.
Section~\ref{sec:representation} proves the converse: whenever $\Box\varphi$ is false, we construct a substitution turning $\varphi$ into a false formula.
Section~\ref{sec:chain} distinguishes the extensions and relates them to Bevan's fixed points.

\section{Preliminaries}\label{sec:frames}
We first state McKinsey's condition precisely and review the basic notions for Kripke frames.
We then introduce truth, validity, and bounded morphisms.
\subsection{Language, Assignments and Kripke Frames}

Let $\Lang$ be the basic propositional modal language. Given a set of propositional letters $\Prop=\{p_0,p_1,\ldots\}$, the set of
well-formed formulas of $\Lang$ is defined inductively as follows:
$$\varphi::=p\mid \neg\varphi\mid (\varphi\wedge\varphi)\mid \Box\varphi\qquad(p\in\Prop).$$
We use the usual Boolean abbreviations, including $\bot$ and $\top$, and write $\Diamond\varphi := \neg\Box\neg\varphi$.
We apply a substitution by uniformly and simultaneously substituting a formula for each letter.

\begin{definition}[Substitution]\label{def:substitution}
    A \textit{propositional substitution} is a map $\sigma_0 : \mathrm{Prop} \to \mathcal{L}$.
The \textit{substitution} extending $\sigma_0$ is the unique map $\sigma : \mathcal{L} \to \mathcal{L}$ satisfying the following conditions for all $\varphi, \psi \in \mathcal{L}$.
\begin{itemize}
\item $\sigma(p) = \sigma_0(p)$ for all $p \in \mathrm{Prop}$.
\item $\sigma(\neg\varphi) = \neg\sigma(\varphi)$.
\item $\sigma(\varphi \wedge \psi) = \sigma(\varphi) \wedge \sigma(\psi)$.
\item $\sigma(\Box\varphi) = \Box\sigma(\varphi)$.
\end{itemize}
\end{definition}
We write $\sigma\varphi$ for $\sigma(\varphi)$ when no ambiguity arises.
We require a truth assignment to agree with the truth tables and to satisfy McKinsey's condition for $\Box$.

\begin{definition}[Proper truth assignment]\label{def:proper}
    A \textit{propositional truth assignment} is a map $v_0:\Prop\to\{0,1\}$.
    A \textit{proper truth assignment} extending $v_0$ is a map $v:\Lang\to\{0,1\}$ satisfying the following conditions for all $\varphi,\psi\in\Lang$.
    \begin{itemize}
        \item
        $v(p)=v_0(p)$ for all $p\in\Prop$.
        \item
        $v(\neg\varphi)=1$ if and only if $v(\varphi)=0$.
        \item
        $v(\varphi\wedge\psi)=1$ if and only if $v(\varphi)=v(\psi)=1$.
        \item
        $v(\Box\varphi)=1$ if and only if $v(\sigma(\varphi))=1$ for every substitution $\sigma:\Lang\to\Lang$.
    \end{itemize}
\end{definition}

We shall construct proper truth assignments from Kripke frames.
We first introduce the underlying frames.

A \textit{Kripke frame} is a pair $\F=(W,R)$, where $W$ is a nonempty set and $R\subseteq W\times W$.
The frame is \textit{finite} if $W$ is finite.
It is \textit{reflexive} or \textit{transitive} if $R$ has the corresponding property.
If $xRy$, we call $y$ a \textit{successor} of $x$.
Define $R(x):=\{y\in W\mid xRy\}$.

For a nonempty subset $W'\subseteq W$, the frame $\F\upharpoonright W':=(W',R\cap(W'\times W'))$ is a \textit{subframe} of $\F$.
To generate a subframe from a nonempty set $A\subseteq W$, start with $W'=A$ and repeatedly add to $W'$ all successors of points already in $W'$.

\begin{definition}[Generated subframe]\label{def:generated}
    Let $(W,R)$ be a Kripke frame and let $\varnothing\ne A\subseteq W$.
    The \textit{subframe generated by $A$} is $(W',R')$, where
    \begin{itemize}
        \item
        $W'$ consists of all points $y\in W$ for which there are $n\ge0$ and points $x_0,\ldots,x_n\in W$ such that $x_0\in A$, $x_n=y$, and $x_iRx_{i+1}$ for every $i<n$.
        \item
        $R'=R\cap(W'\times W')$.
    \end{itemize}
\end{definition}

The frames we use are finite, reflexive and transitive.
In some of them, $R$ is also \textit{antisymmetric},\footnote{$R$ is antisymmetric if $xRy\wedge yRx$ implies $x=y$ for all $x,y\in W$.} so it is a \textit{partial order}.
In others, there are distinct points $x,y$ such that $xRy$ and $yRx$.

We next introduce \textit{point-generated subframes} and \textit{clusters}.
Let $\F=(W,R)$ be a Kripke frame and let $R^*$ be the \textit{reflexive transitive closure} of $R$.
For $x\in W$, let $R^*(x):=\{y\in W\mid xR^* y\}$.
Note that
$$R^*(x)=\{y\in W\mid\exists m\ge0\,\exists x_0,\ldots,x_m\in W\,(x_0=x\wedge x_m=y\wedge\forall i<m\, (x_iRx_{i+1}))\}.$$
For $x\in W$, the \textit{subframe generated by $x$} is $\F\upharpoonright R^*(x)$.
A \textit{root} is a point $x$ with $R^*(x)=W$, and an \textit{endpoint} is a point $e$ with $R^*(e)=\{e\}$.
If $R$ is reflexive and transitive, then $R^*(x)=R(x)$, so the subframe generated by $x$ is $\F\upharpoonright R(x)$.

Let $\F=(W,R)$ be a transitive frame.
For $x\in W$, the \textit{cluster} containing $x$ is
$$C_x:=\{y\in W\mid (x=y)\vee(xRy\wedge yRx)\}.$$
The relation $x\sim y$ defined by $y\in C_x$ is an equivalence relation, and the clusters are its equivalence classes.

Define an order on the clusters by $C_x\preceq C_y$ iff $x=y$ or $xRy$.
If $x'\in C_x$ and $y'\in C_y$, transitivity gives $(x=y\vee xRy)\iff(x'=y'\vee x'Ry')$, so the order is well defined.
It is reflexive and transitive.
If $C_x\preceq C_y\preceq C_x$, then $x=y$ or $xRy\wedge yRx$, so $C_x=C_y$.

\begin{example}\label{ex:cones-clusters}
    Let $W=\{a,b,c,d,e\}$, and let $R$ be the reflexive and transitive relation shown below.
    \begin{itemize}
        \item
        The root is $a$, and the only endpoint is $e$.
        \item
        The points $b$ and $c$ generate the same subframe, with domain $R(b)=R(c)=\{b,c,e\}$.
        The subframe generated by $d$ has domain $R(d)=\{d,e\}$.
        \item
        The clusters are $C_a=\{a\}$, $C_b=C_c=\{b,c\}$, $C_d=\{d\}$, and $C_e=\{e\}$.
        \item
        $C_a\preceq C_b\preceq C_e$ and $C_a\preceq C_d\preceq C_e$, while $C_b\npreceq C_d$ and $C_d\npreceq C_b$.
    \end{itemize}

    Reflexive arrows and some arrows implied by transitivity are omitted.

    \begin{center}
    \begin{tikzpicture}[x=1cm,y=1cm,font=\small]
        \begin{scope}
            \node at (0,-.65) {The frame $(W,R)$};

            \node[point,label=below:$a$] (a) at (0,0) {};
            \node[point,label=below:$b$] (b) at (-1.05,1.3) {};
            \node[point,label=below:$c$] (c) at (-.25,1.3) {};
            \node[point,label=below:$d$] (d) at (1.05,1.3) {};
            \node[point,label={[fill=white,inner sep=1pt]above:$e$}] (e) at (0,2.6) {};

            \draw[edge] (a) -- (b);
            \draw[edge] (a) -- (c);
            \draw[edge] (a) -- (d);
            \draw[edge] (b) -- (e);
            \draw[edge] (c) -- (e);
            \draw[edge] (d) -- (e);
            \draw[edge] (b) to[bend left=22] (c);
            \draw[edge] (c) to[bend left=22] (b);
        \end{scope}

        \begin{scope}[xshift=4.5cm]
            \path[
                draw=diagramblue,
                fill=diagramblue!7,
                rounded corners=5pt,
                thick
            ]
                (-1.42,.85) --
                (.05,.85) --
                (.40,3.20) --
                (-.25,3.30) --
                (-1.42,1.6) -- cycle;

            \path[
                draw=orange!85!black,
                fill=orange!7,
                fill opacity=.5,
                rounded corners=5pt,
                thick,
                dashed
            ]
                (.65,.85) --
                (1.42,.85) --
                (1.42,1.65) --
                (.26,3.30) --
                (-.45,3.18) -- cycle;

            \node[point,label=below:$a$] (a) at (0,0) {};
            \node[point,label=below:$b$] (b) at (-1.05,1.3) {};
            \node[point,label=below:$c$] (c) at (-.25,1.3) {};
            \node[point,label=below:$d$] (d) at (1.05,1.3) {};
            \node[point,label={[fill=white,inner sep=1pt]above:$e$}] (e) at (0,2.6) {};

            \draw[edge,gray!55] (a) -- (b);
            \draw[edge,gray!55] (a) -- (c);
            \draw[edge,gray!55] (a) -- (d);
            \draw[edge,diagramblue] (b) -- (e);
            \draw[edge,diagramblue] (c) -- (e);
            \draw[edge,orange!85!black] (d) -- (e);
            \draw[edge,diagramblue] (b) to[bend left=22] (c);
            \draw[edge,diagramblue] (c) to[bend left=22] (b);

            \node at (0,-.65)
                {Domains {\color{diagramblue}$R(b)=R(c)$} and {\color{orange!85!black}$R(d)$}};
        \end{scope}

        \begin{scope}[xshift=9cm]
            \node at (0,-.65) {Clusters ordered by $\preceq$};

            \node[draw,rounded corners,inner sep=4pt]
                (ca) at (0,0) {$\{a\}$};
            \node[cluster,inner sep=4pt]
                (cbc) at (-.85,1.3) {$\{b,c\}$};
            \node[draw,rounded corners,inner sep=4pt]
                (cd) at (.85,1.3) {$\{d\}$};
            \node[draw,rounded corners,inner sep=4pt]
                (ce) at (0,2.6) {$\{e\}$};

            \draw[edge] (ca) -- (cbc);
            \draw[edge] (ca) -- (cd);
            \draw[edge] (cbc) -- (ce);
            \draw[edge] (cd) -- (ce);
        \end{scope}
    \end{tikzpicture}
\end{center}
\end{example}

\subsection{Validity and Bounded Morphisms}\label{sec:validity}

We now define truth at a point and validity on a frame.
Fix a Kripke frame $\F=(W,R)$.
A \textit{valuation} on $\F$ is a map $V : \mathrm{Prop} \to \wp(W)$, where $\wp(W)$ denotes the power set of $W$.

\begin{definition}[Truth and validity]
    Let $V$ be a valuation on $\F$.
    For $x \in W$, we define the relation $\F, V, x \models \varphi$ inductively on $\varphi \in \mathcal{L}$ by the following clauses:
    \begin{itemize}
        \item
        $\F,V,x\models p$ if and only if $x\in V(p)$.
        \item
        $\F,V,x\models\neg\varphi$ if and only if $\F,V,x\not\models\varphi$.
        \item
        $\F,V,x\models\varphi\wedge\psi$ if and only if $\F,V,x\models\varphi$ and $\F,V,x\models\psi$.
        \item
        $\F,V,x\models\Box\varphi$ if and only if $\F,V,y\models\varphi$ for every $y\in R(x)$.
    \end{itemize}
    When $\F, V, x \models \varphi$, we say that $\varphi$ is \textit{true at $x$ in $\F$ under $V$}.
    We write $\F, V \models \varphi$ if $\F, V, x \models \varphi$ for every $x \in W$.
    Finally, $\varphi$ is \textit{valid in $\F$}, written $\F \models \varphi$, if $\F, V \models \varphi$ for every valuation $V$ on $\F$.
\end{definition}

The \textit{truth set} of $\varphi$ in $\F$ under $V$ is $\llbracket \varphi \rrbracket^{\F, V} := \{x \in W \mid \F, V, x \models \varphi\}$.
For a nonempty $U \subseteq W$, define the \textit{restricted valuation} $V_U$ on $\F \upharpoonright U$ by $V_U(p) := V(p) \cap U$ for each $p \in \mathrm{Prop}$.

\begin{definition}[Logics of frames]\label{def:logic-frame}
    The \textit{logic} of a frame $\F$ is $\Log(\F):=\{\varphi\in\Lang\mid\F\models\varphi\}$.
\end{definition}

We shall use two standard facts about truth and validity.

\begin{lemma}\label{lem:validity}
    Let $\F=(W,R)$ be a Kripke frame.
    \begin{enumerate}
        \item
        If $\F\upharpoonright U$ is a generated subframe and $V$ is a valuation on $\F$, then $\sem{\varphi}^{\F\upharpoonright U,V_U}=\sem{\varphi}^{\F,V}\cap U$ for every $\varphi\in\Lang$.
        \item
        If $\F\models\varphi$, then $\F\models\sigma\varphi$ for every substitution $\sigma$.
    \end{enumerate}
\end{lemma}

\begin{proof}
    For (1), see Blackburn, de Rijke, and Venema \parencite[Proposition~2.6]{BlackburnDeRijkeVenema2001}.
    For (2), given $V$, define a valuation $V^\sigma$ on $\F$ by $V^\sigma(p) := \llbracket \sigma p \rrbracket^{\F, V}$.
    Induction on $\varphi$ gives $\llbracket \sigma\varphi \rrbracket^{\F, V} = \llbracket \varphi \rrbracket^{\F, V^\sigma}$, which is $W$ if $\F \models \varphi$.
\end{proof}

Every valuation on a generated subframe $\F \upharpoonright U$ extends to $\F$, so Lemma~\ref{lem:validity}(1) yields $\mathbf{Logic}(\F) \subseteq \mathbf{Logic}(\F \upharpoonright U)$.

We next consider maps between frames that preserve the truth of formulas.
For a map $f$ to preserve the truth of $\Box\varphi$, the successors of $f(x)$ must be precisely the images of the successors of $x$. This motivates the following definition.

\begin{definition}[Bounded morphism]\label{def:bounded}
    Let $\F=(W,R)$ and $\F'=(W',R')$ be frames.
    A map $f:W\to W'$ is a \textit{bounded morphism} from $\F$ to $\F'$ if
    $$f[R(x)]=R'(f(x))\text{ for every }x\in W.$$
\end{definition}

\begin{lemma}\label{lem:bounded}
    Let $f$ be a bounded morphism from $\F$ to $\F'$.
    Let $V$ and $V'$ be valuations on $\F$ and $\F'$, respectively.
    For any $\varphi \in \mathcal{L}$, if $V(p)=f^{-1}(V'(p))$ for every letter $p$ occurring in $\varphi$, then
    $$\F,V,x\models\varphi\iff\F',V',f(x)\models\varphi$$
    for every $x\in W$.
    In particular, if $f$ is onto, then $\Log(\F)\subseteq\Log(\F')$.
\end{lemma}

\begin{proof}
    We use induction on $\varphi$.
    The hypothesis gives the assertion for letters, and the Boolean cases follow from the truth tables.
    For $\varphi=\Box\psi$, the induction hypothesis gives
    \begin{align*}
        \F,V,x\models\Box\psi
            &\iff f[R(x)]\subseteq\sem{\psi}^{\F',V'}\\
            &\iff R'(f(x))\subseteq\sem{\psi}^{\F',V'}\\
            &\iff \F',V',f(x)\models\Box\psi.
    \end{align*}
    Now suppose $f$ is onto.
    Given any valuation $V'$ on $\F'$, define a valuation $V$ on $\F$ by $V(p) := f^{-1}(V'(p))$ for each $p \in \mathrm{Prop}$.
    If $\varphi$ fails at a point $y \in W'$ under $V'$, then $\varphi$ fails under $V$ at any $x \in W$ with $f(x) = y$. Hence, $\mathbf{Logic}(\F) \subseteq \mathbf{Logic}(\F')$.
\end{proof}

\section{Expanded Frames and Their Logics}\label{sec:expandedlogic}
In this section we introduce the expanded frames, define their logics $\mathsf{E}_k$, and show how Grzegorczyk's formula detects clusters of size at least $2$.

\subsection{Expanded Frames}\label{sec:expanded}
We shall construct finite reflexive and transitive frames in which different points can reach the same endpoints.
Before giving the formal definition, we explain the idea behind the construction.

Fix $n, k \ge 1$.
Suppose a frame has $n$ endpoints, numbered $1, \dots, n$, with a cluster of $k$ points immediately below each endpoint.
We describe each point $x$ of the frame by a \textit{vector} in $\{0, 1, 2\}^n$.
Entry $j$ is $0$ if $x$ can reach both endpoint $j$ and the cluster below it, $1$ if it can reach only endpoint $j$, and $2$ if it can reach neither.

For $n \ge 1$, let $\mathbb{N}_n := \{1, \dots, n\}$.
For vectors $\vec{u} = (u_1, \dots, u_n)$ and $\vec{w} = (w_1, \dots, w_n)$, write $\vec{u} \le \vec{w}$ if $u_j \le w_j$ for every $j \in \mathbb{N}_n$.
Suppose $x$ and $y$ have vectors $\vec{u}$ and $\vec{w}$, respectively.
If $y$ is a successor of $x$, then by transitivity $x$ can reach every point that $y$ can reach, so $\vec{u} \le \vec{w}$.

In $(\{0, 1, 2\}^n, \le)$, the vector $\vec{2} := (2, \dots, 2)$ lies above every other vector and would be the only endpoint.
We therefore exclude $\vec{2}$ and set $\2_n := \{0, 1, 2\}^n \setminus \{\vec{2}\}$.
For each $j \in \mathbb{N}_n$, let $\vec{2}_j^0$ and $\vec{2}_j^1$ be the vectors obtained from $\vec{2}$ by changing entry $j$ to $0$ and $1$, respectively.
In $(\2_n, \le)$, the endpoints are precisely $\vec{2}_1^1, \dots, \vec{2}_n^1$, and $\vec{2}_j^0$ lies immediately below $\vec{2}_j^1$.
To place a cluster of $k$ points below each endpoint, we replace each $\vec{2}_j^0$ by a cluster of $k$ points.
The following definition makes this construction precise.

\begin{definition}[Expanded frame]\label{def:doubled}
    Let $n,k\ge1$.
    For each $j\in\mathbb{N}_{n}$, replace $\vec{2}_j^0$ by a set $K_j:=\{k_j^b\mid 0\le b<k\}$ of $k$ points, all distinct and new.
    The \textit{expanded frame} $\E_n^{(k)}=(W_n,R_n)$ is defined as follows.
    \begin{itemize}
        \item
        $W_n:=\bigl(\2_n\setminus\{\vec{2}_j^0\mid j\in\mathbb{N}_{n}\}\bigr)\cup\bigcup_{j=1}^n K_j$.
        \item
        To each point $x\in W_n$ assign its vector $\pi_n(x)\in\2_n$ by
        $$\pi_n(x):=\begin{cases}
            x & \text{if }x\in W_n\cap\2_n,\\
            \vec{2}_j^0 & \text{if }x\in K_j.
        \end{cases}$$
        \item
        $xR_n y$ iff $\pi_n(x)\le\pi_n(y)$.
    \end{itemize}
\end{definition}

In $\E_n^{(k)}$, $n$ is the number of entries in each vector and $k$ is the number of points in each $K_j$.
When $k$ is clear from the context, we omit it from the notation for $W_n$, $R_n$, $\pi_n$, and $K_j$.
Since $\le$ is reflexive and transitive, so is $R_n$.
For $k = 1$, $\pi_n$ is a bijection from $W_n$ onto $\2_n$, so it identifies $\E_n^{(1)}$ with $(\2_n, \le)$.

Fix $j \in \mathbb{N}_n$ and let $x \in K_j$.
Since $\pi_n(x) = \vec{2}_j^0$, any successor $y$ of $x$ satisfies $\vec{2}_j^0 \le \pi_n(y)$.
Because $\vec{2}$ is excluded, $\pi_n(y)$ can only be $\vec{2}_j^0$ or $\vec{2}_j^1$.
Thus, the successors of $x$ are precisely the points of $K_j$ and $\vec{2}_j^1$.
Since $\vec{2}_j^1$ is an endpoint of $(\2_n, \le)$, its only successor in $\E_n^{(k)}$ is itself.

\begin{definition}[Axes]\label{def:axes}
    For $j\in\mathbb{N}_{n}$, we call $K_j\cup\{\vec{2}_j^1\}$ \textit{axis $j$} of $\E_n^{(k)}$.
\end{definition}

One point-generated subframe of $\E_n^{(k)}$ will be particularly useful.
Let $\vec{1}^n := (1, \dots, 1) \in \{0, 1, 2\}^n$ and $\2_n^+ := \{1, 2\}^n \setminus \{\vec{2}\}$.
Because $\2_n^+$ consists of the vectors in $\2_n$ with no entry equal to $0$, we have $\2_n^+ \subseteq W_n$ and $R_n(\vec{1}^n) = \2_n^+$.
The subframe generated by $\vec{1}^n$ is therefore $\E_n^{(k)} \upharpoonright \2_n^+$.
The next example shows this subframe in blue.

\begin{example}\label{ex:first-doubled-frames}
    Let $k = 2$.
    The diagrams below show $\E_1^{(2)}$, $\E_3^{(2)}$, and the subframe $\E_3^{(2)} \upharpoonright \2_3^+$.
    Each oval represents a two-point cluster.
    An arrow to or from an oval applies to both points in it.
    We omit reflexive arrows and arrows that follow by transitivity.

    \begingroup
    \centering
    \pgfdeclarelayer{yframeedges}
    \pgfsetlayers{yframeedges,main}
    \begin{tikzpicture}[x=.85cm,y=.72cm,font=\fontsize{6.5}{7.5}\selectfont,
        vector point/.style={fill=white,inner sep=.6pt,outer sep=.4pt,text=black!75},
        cone point/.style={vector point,text=diagramblue},
        comparison point/.style={vector point,text=orange!85!black,draw=orange!85!black,fill=orange!5,rounded corners=2pt},
        frame arrow/.style={-{Stealth[length=2.2pt]},line width=.3pt,draw=gray!55},
        cone arrow/.style={-{Stealth[length=2.6pt]},line width=.65pt,draw=diagramblue}
    ]
        \begin{scope}[xshift=-4.7cm]
            \node[cone point] (axis-end) at (0,5) {$(1)$};
            \node[draw=gray!75,fill=white,ellipse,minimum width=8mm,minimum height=4mm,inner sep=0pt] (axis-cluster) at (0,1.7) {};
            \fill ([xshift=-1.4mm]axis-cluster.center) circle[radius=.9pt];
            \fill ([xshift=1.4mm]axis-cluster.center) circle[radius=.9pt];
            \node[below=2pt of axis-cluster,align=center,inner sep=.4pt] {$K_1$\\$(0)$};
            \begin{pgfonlayer}{yframeedges}
                \draw[frame arrow] (axis-cluster) -- (axis-end);
            \end{pgfonlayer}
            \node[font=\small] at (0,-1) {$\E_1^{(2)}$};
        \end{scope}
        \node[vector point] (d000) at (0,0) {$(0,0,0)$};
        \node[vector point] (d001) at (-1.8,1.25) {$(0,0,1)$};
        \node[vector point] (d010) at (0,1.25) {$(0,1,0)$};
        \node[vector point] (d100) at (1.8,1.25) {$(1,0,0)$};
        \node[vector point] (d002) at (-3.6,2.5) {$(0,0,2)$};
        \node[comparison point] (d011) at (-1.8,2.5) {$(0,1,1)$};
        \node[vector point] (d020) at (-0.6,2.5) {$(0,2,0)$};
        \node[vector point] (d110) at (0.6,2.5) {$(1,1,0)$};
        \node[comparison point] (d101) at (1.8,2.5) {$(1,0,1)$};
        \node[vector point] (d200) at (3.6,2.5) {$(2,0,0)$};
        \node[vector point] (d012) at (-3.6,3.75) {$(0,1,2)$};
        \node[vector point] (d021) at (-2.4,3.75) {$(0,2,1)$};
        \node[vector point] (d102) at (-1.2,3.75) {$(1,0,2)$};
        \node[cone point] (d111) at (0,3.75) {$(1,1,1)$};
        \node[vector point] (d120) at (1.2,3.75) {$(1,2,0)$};
        \node[vector point] (d201) at (2.4,3.75) {$(2,0,1)$};
        \node[vector point] (d210) at (3.6,3.75) {$(2,1,0)$};
        \node[draw=gray!75,fill=white,ellipse,minimum width=8mm,minimum height=4mm,inner sep=0pt] (d022) at (-3.6,5) {};
        \fill ([xshift=-1.4mm]d022.center) circle[radius=.9pt];
        \fill ([xshift=1.4mm]d022.center) circle[radius=.9pt];
        \node[above=1pt of d022,fill=white,inner sep=.4pt] {$K_1$};
        \node[below=1pt of d022,fill=white,inner sep=.4pt] {$(0,2,2)$};
        \node[cone point] (d112) at (-2.1,5) {$(1,1,2)$};
        \node[cone point] (d121) at (-0.7,5) {$(1,2,1)$};
        \node[draw=gray!75,fill=white,ellipse,minimum width=8mm,minimum height=4mm,inner sep=0pt] (d202) at (0.7,5) {};
        \fill ([xshift=-1.4mm]d202.center) circle[radius=.9pt];
        \fill ([xshift=1.4mm]d202.center) circle[radius=.9pt];
        \node[above=1pt of d202,fill=white,inner sep=.4pt] {$K_2$};
        \node[below=1pt of d202,xshift=-3mm,fill=white,inner sep=.4pt] {$(2,0,2)$};
        \node[cone point] (d211) at (2.1,5) {$(2,1,1)$};
        \node[draw=gray!75,fill=white,ellipse,minimum width=8mm,minimum height=4mm,inner sep=0pt] (d220) at (3.6,5) {};
        \fill ([xshift=-1.4mm]d220.center) circle[radius=.9pt];
        \fill ([xshift=1.4mm]d220.center) circle[radius=.9pt];
        \node[above=1pt of d220,fill=white,inner sep=.4pt] {$K_3$};
        \node[below=1pt of d220,fill=white,inner sep=.4pt] {$(2,2,0)$};
        \node[cone point] (d122) at (-2.2,6.25) {$(1,2,2)$};
        \node[cone point] (d212) at (0,6.25) {$(2,1,2)$};
        \node[cone point] (d221) at (2.2,6.25) {$(2,2,1)$};
        \begin{pgfonlayer}{yframeedges}
            \draw[frame arrow] (d000) -- (d100);
            \draw[frame arrow] (d000) -- (d010);
            \draw[frame arrow] (d000) -- (d001);
            \draw[frame arrow] (d001) -- (d101);
            \draw[frame arrow] (d001) -- (d011);
            \draw[frame arrow] (d001) -- (d002);
            \draw[frame arrow] (d002) -- (d102);
            \draw[frame arrow] (d002) -- (d012);
            \draw[frame arrow] (d010) -- (d110);
            \draw[frame arrow] (d010) -- (d020);
            \draw[frame arrow] (d010) -- (d011);
            \draw[frame arrow] (d011) -- (d111);
            \draw[frame arrow] (d011) -- (d021);
            \draw[frame arrow] (d011) -- (d012);
            \draw[frame arrow] (d012) -- (d112);
            \draw[frame arrow] (d012) -- (d022);
            \draw[frame arrow] (d020) -- (d120);
            \draw[frame arrow] (d020) -- (d021);
            \draw[frame arrow] (d021) -- (d121);
            \draw[frame arrow] (d021) -- (d022);
            \draw[frame arrow] (d022) -- (d122);
            \draw[frame arrow] (d100) -- (d200);
            \draw[frame arrow] (d100) -- (d110);
            \draw[frame arrow] (d100) -- (d101);
            \draw[frame arrow] (d101) -- (d201);
            \draw[frame arrow] (d101) -- (d111);
            \draw[frame arrow] (d101) -- (d102);
            \draw[frame arrow] (d102) -- (d202);
            \draw[frame arrow] (d102) -- (d112);
            \draw[frame arrow] (d110) -- (d210);
            \draw[frame arrow] (d110) -- (d120);
            \draw[frame arrow] (d110) -- (d111);
            \draw[cone arrow] (d111) -- (d211);
            \draw[cone arrow] (d111) -- (d121);
            \draw[cone arrow] (d111) -- (d112);
            \draw[cone arrow] (d112) -- (d212);
            \draw[cone arrow] (d112) -- (d122);
            \draw[frame arrow] (d120) -- (d220);
            \draw[frame arrow] (d120) -- (d121);
            \draw[cone arrow] (d121) -- (d221);
            \draw[cone arrow] (d121) -- (d122);
            \draw[frame arrow] (d200) -- (d210);
            \draw[frame arrow] (d200) -- (d201);
            \draw[frame arrow] (d201) -- (d211);
            \draw[frame arrow] (d201) -- (d202);
            \draw[frame arrow] (d202) -- (d212);
            \draw[frame arrow] (d210) -- (d220);
            \draw[frame arrow] (d210) -- (d211);
            \draw[cone arrow] (d211) -- (d221);
            \draw[cone arrow] (d211) -- (d212);
            \draw[frame arrow] (d220) -- (d221);
        \end{pgfonlayer}
        \node[font=\small] at (0,-1) {$\E_3^{(2)}$};
        \begin{scope}[xshift=6.9cm]
            \node[cone point,align=center,font=\fontsize{7.5}{8.5}\selectfont] (m123) at (0,0) {$\{1,2,3\}$\\{\color{gray!75}\fontsize{6.5}{7.5}\selectfont$(1,1,1)$}};
            \node[cone point,align=center,font=\fontsize{7.5}{8.5}\selectfont] (m12) at (-2,3.125) {$\{1,2\}$\\{\color{gray!75}\fontsize{6.5}{7.5}\selectfont$(1,1,2)$}};
            \node[cone point,align=center,font=\fontsize{7.5}{8.5}\selectfont] (m13) at (0,3.125) {$\{1,3\}$\\{\color{gray!75}\fontsize{6.5}{7.5}\selectfont$(1,2,1)$}};
            \node[cone point,align=center,font=\fontsize{7.5}{8.5}\selectfont] (m23) at (2,3.125) {$\{2,3\}$\\{\color{gray!75}\fontsize{6.5}{7.5}\selectfont$(2,1,1)$}};
            \node[cone point,align=center,font=\fontsize{7.5}{8.5}\selectfont] (m1) at (-2.4,6.25) {$\{1\}$\\{\color{gray!75}\fontsize{6.5}{7.5}\selectfont$(1,2,2)$}};
            \node[cone point,align=center,font=\fontsize{7.5}{8.5}\selectfont] (m2) at (0,6.25) {$\{2\}$\\{\color{gray!75}\fontsize{6.5}{7.5}\selectfont$(2,1,2)$}};
            \node[cone point,align=center,font=\fontsize{7.5}{8.5}\selectfont] (m3) at (2.4,6.25) {$\{3\}$\\{\color{gray!75}\fontsize{6.5}{7.5}\selectfont$(2,2,1)$}};
            \begin{pgfonlayer}{yframeedges}
                \draw[cone arrow] (m123) -- (m23);
                \draw[cone arrow] (m123) -- (m13);
                \draw[cone arrow] (m123) -- (m12);
                \draw[cone arrow] (m12) -- (m2);
                \draw[cone arrow] (m12) -- (m1);
                \draw[cone arrow] (m13) -- (m3);
                \draw[cone arrow] (m13) -- (m1);
                \draw[cone arrow] (m23) -- (m3);
                \draw[cone arrow] (m23) -- (m2);
            \end{pgfonlayer}
            \node[font=\small] at (0,-1) {$\E_3^{(2)}\upharpoonright\2_3^+$};
        \end{scope}
    \end{tikzpicture}
    \par
\endgroup

    \begin{itemize}
    \item The subframe of $\E_3^{(2)}$ on each axis is isomorphic to $\E_1^{(2)}$.
    For instance, axis $1$ of $\E_3^{(2)}$ consists of the two points with vector $(0, 2, 2)$ and the endpoint $(1, 2, 2)$.
    \item The orange points $(0, 1, 1)$ and $(1, 0, 1)$ can reach all three endpoints.
    Among the two-point clusters, $(0, 1, 1)$ can reach only $K_1$, whereas $(1, 0, 1)$ can reach only $K_2$.
    \item The blue points are those of the subframe $\E_3^{(2)} \upharpoonright \2_3^+$ generated by $(1, 1, 1)$.
    In the vector of each blue point, every entry is $1$ or $2$, so the point can reach endpoint $j$ if and only if entry $j$ is $1$.
    On the right, each blue point is shown with the set of such indices $j$; for instance, $(1, 2, 1)$ corresponds to $\{1, 3\}$.
    \item For a finite nonempty set $X$, the frame $(\wp(X) \setminus \{\varnothing\}, \supseteq)$ is called the \textit{Medvedev frame} on $X$.
    The correspondence on the right shows that $\E_3^{(2)} \upharpoonright \2_3^+$ is isomorphic to the Medvedev frame on $\mathbb{N}_3$.
    More generally, $\E_n^{(k)} \upharpoonright \2_n^+$ is isomorphic to the Medvedev frame on $\mathbb{N}_n$.
\end{itemize}
\end{example}

Write $[\pi_n(x)]_j$ for entry $j$ of $\pi_n(x)$.
The next lemma records the basic properties of $\E_n^{(k)}$, including how to read off the accessible endpoints and clusters from $\pi_n(x)$.

\begin{lemma}\label{lem:axes}
    Let $n,k\ge1$, $x\in W_n$, $j\in\mathbb{N}_{n}$ and $0\le b<k$.
    \begin{enumerate}
        \item
        Each $K_j$ is a cluster of $\E_n^{(k)}$.
        Every other cluster is a singleton.
        \item
        The endpoints of $\E_n^{(k)}$ are exactly $\vec{2}_1^1,\ldots,\vec{2}_n^1$.
        \item
        $xR_n\vec{2}_j^1\iff[\pi_n(x)]_j<2$ and $xR_n k_j^b\iff[\pi_n(x)]_j=0$.
        \item
        Every point can reach an endpoint, and $R_n(k_j^b)=K_j\cup\{\vec{2}_j^1\}$.
    \end{enumerate}
\end{lemma}

\begin{proof}
    \begin{enumerate}
        \item
        For $u,v\in W_n$,
        $$uR_n v\wedge vR_n u\iff\pi_n(u)\le\pi_n(v)\wedge\pi_n(v)\le\pi_n(u)\iff\pi_n(u)=\pi_n(v).$$
        The points with vector $\vec{2}_j^0$ form $K_j$, and every other vector represents just one point.

        \item
        Since $\vec{2}$ is excluded, $\vec{2}_j^1 \le \pi_n(y)$ iff $\pi_n(y) = \vec{2}_j^1$, that is, iff $y = \vec{2}_j^1$.
        Thus, $\vec{2}_j^1$ is an endpoint.
        Conversely, if $u$ is an endpoint, then $\pi_n(u) \neq \vec{2}$, so we may choose $i \in \mathbb{N}_n$ with $[\pi_n(u)]_i < 2$.
        Then $\pi_n(u) \le \vec{2}_i^1$, so $\vec{2}_i^1 \in R_n(u) = \{u\}$.

        \item
        Every entry of $\vec{2}_j^1$ and $\vec{2}_j^0$ other than entry $j$ is $2$, so $[\pi_n(x)]_i \le 2$ holds automatically for all $i \neq j$.
        Hence, $\pi_n(x) \le \vec{2}_j^1$ iff $[\pi_n(x)]_j < 2$, and $\pi_n(x) \le \vec{2}_j^0$ iff $[\pi_n(x)]_j = 0$.

        \item
        Some entry of $\pi_n(x)$ is less than $2$, so (3) gives an accessible endpoint.
        Moreover, $k_j^bR_n y$ iff $\vec{2}_j^0\le\pi_n(y)$, that is, iff $\pi_n(y)\in\{\vec{2}_j^0,\vec{2}_j^1\}$.
        \qedhere
    \end{enumerate}
\end{proof}

\subsection{The Logics $\mathsf{E}_k$}
\begin{definition}[Logics of the expanded frames]\label{def:modal-validity}
    For $k\ge1$, the logic of the class $\{\E_n^{(k)}\mid n\ge1\}$ is
    $$\mathsf{E}_k:=\bigcap_{n\ge1}\Log(\E_n^{(k)}).$$
\end{definition}

By Lemma~\ref{lem:validity}(2), each $\mathsf{E}_k$ is closed under substitution.
For $k = 1$, it suffices to test validity on the Medvedev subframes $\E_n^{(1)} \upharpoonright \2_n^+$.
Hence, $\mathsf{E}_1$ is the logic $\mathsf{Med}$ of Bacon and Fine \cite[Definition~4.3.4]{BaconFine2024}.

To see why, we shall map $\E_{2n}^{(1)} \upharpoonright \2_{2n}^+$ onto $\E_n^{(1)}$ by a bounded morphism and apply Lemma \ref{lem:bounded}.
Specifically, we split each vector in $\2_{2n}^+$ into $n$ pairs from $\{1, 2\}^2$ and map each pair to the number of entries equal to $2$.
Thus, $(1, 1)$ maps to $0$, $(1, 2)$ and $(2, 1)$ map to $1$, and $(2, 2)$ maps to $2$.
For example, when $n = 2$, the vector $(1, 1, 2, 2)$ maps to $(0, 2)$.

\begin{lemma}\label{lem:positive-vectors}
    $\mathsf{E}_1=\bigcap_{n\ge1}\Log(\E_n^{(1)}\upharpoonright\2_n^+)$.
\end{lemma}

\begin{proof}
    For each $n \ge 1$, we have $\2_n^+ = R_n(\vec{1}^n)$, so $\E_n^{(1)} \upharpoonright \2_n^+$ is a generated subframe of $\E_n^{(1)}$.
    By Lemma~\ref{lem:validity}(1), $\Log(\E_n^{(1)}) \subseteq \Log(\E_n^{(1)} \upharpoonright \2_n^+)$ for every $n \ge 1$, which gives the inclusion from left to right.

    For the converse, fix $n \ge 1$.
    We construct a bounded morphism $f$ from $\E_{2n}^{(1)} \upharpoonright \2_{2n}^+$ onto $\E_n^{(1)}$.
    For each $\vec{u} = (u_1, \dots, u_{2n}) \in \2_{2n}^+$, consider the vector $\vec{w}=(w_1, \dots, w_n)$ given by
    $$w_j := u_{2j-1} + u_{2j} - 2 \qquad (j \in \mathbb{N}_n).$$
    Since $u_{2j-1}, u_{2j} \in \{1, 2\}$, each $w_j$ lies in $\{0, 1, 2\}$ and counts how many entries of $(u_{2j-1}, u_{2j})$ are $2$.
    At least one entry of $\vec{u}$ is $1$, so $\vec{w} \ne \vec{2}$ and hence $\vec{w} \in \2_n$.
    Because $\pi_n$ is a bijection from $W_n$ onto $\2_n$, we  may define $f(\vec{u}) \in W_n$ to be the unique point with $\pi_n(f(\vec{u})) = \vec{w}$.

    We first verify that $f$ is a bounded morphism.
    If $\vec{u} R_{2n} \vec{u}'$ in $\E_{2n}^{(1)} \upharpoonright \2_{2n}^+$, then $\vec{u} \le \vec{u}'$, so $u_{2j-1} + u_{2j} - 2 \le u'_{2j-1} + u'_{2j} - 2$ for each $j$.
    Hence $\pi_n(f(\vec{u})) \le \pi_n(f(\vec{u}'))$, which means $f(\vec{u}) R_n f(\vec{u}')$.

    Conversely, suppose $f(\vec{u}) R_n y$ in $\E_n^{(1)}$, so $[\pi_n(f(\vec{u}))]_j \le [\pi_n(y)]_j$ for each $j$.
    Define $\vec{v} = (v_1, \dots, v_{2n}) \in \{1, 2\}^{2n}$ by setting, for each $j$,
    $$(v_{2j-1}, v_{2j}) := \begin{cases}
    (u_{2j-1}, u_{2j}) & \text{if } [\pi_n(y)]_j = [\pi_n(f(\vec{u}))]_j,\\
    (1, 2) & \text{if } [\pi_n(f(\vec{u}))]_j = 0 \text{ and } [\pi_n(y)]_j = 1,\\
    (2, 2) & \text{if } [\pi_n(f(\vec{u}))]_j < [\pi_n(y)]_j = 2.
    \end{cases}$$
    In the second case, $[\pi_n(f(\vec{u}))]_j = 0$ forces $(u_{2j-1}, u_{2j}) = (1, 1) \le (1, 2)$.
    Thus $(u_{2j-1}, u_{2j}) \le (v_{2j-1}, v_{2j})$ and $v_{2j-1} + v_{2j} - 2 = [\pi_n(y)]_j$ in all three cases.
    Since $\pi_n(y) \ne \vec{2}$, some entry of $\pi_n(y)$ is less than $2$, so at least one entry of $\vec{v}$ is $1$; hence $\vec{v} \in \2_{2n}^+$.
    It follows that $\vec{u} R_{2n} \vec{v}$ and $f(\vec{v}) = y$.
    Therefore, $f[R_{2n}(\vec{u})] = R_n(f(\vec{u}))$, so $f$ is a bounded morphism.

    Moreover, $\pi_n(f(\vec{1}^{2n})) = (0, \dots, 0)$, so $f(\vec{1}^{2n})$ is a root of $\E_n^{(1)}$.
    Since $f$ is a bounded morphism, we obtain
    $$f[\2_{2n}^+] = f[R_{2n}(\vec{1}^{2n})] = R_n(f(\vec{1}^{2n})) = W_n,$$
    so $f$ is onto.
    By Lemma~\ref{lem:bounded}, $\Log(\E_{2n}^{(1)}\upharpoonright \2_{2n}^+) \subseteq \Log(\E_n^{(1)})$ for every $n \ge 1$.
    Hence $\bigcap_{m \ge 1} \Log(\E_m^{(1)} \upharpoonright \2_m^+) \subseteq \bigcap_{n \ge 1} \Log(\E_n^{(1)}) = \mathsf{E}_1$.
\end{proof}

\subsection{Grzegorczyk's Formula}\label{sec:grz}

In $\E_n^{(1)}$, distinct points have different sets of successors.
For $k \ge 2$, however, points in the same cluster $K_j$ have the same successors, yet a formula may be true at one and false at another.
On any finite reflexive and transitive frame, the failure of Grzegorczyk's formula $G(\varphi)$ detects a cluster of this kind.
For $\varphi \in \mathcal{L}$, let
$$H(\varphi) := \Box(\varphi \to \Box\varphi) \to \varphi, \qquad G(\varphi) := \Box H(\varphi) \to \varphi.$$

\begin{lemma}\label{lem:grzdou}
    For every $k\ge2$, $\E_1^{(k)}\not\models G(p)$.
\end{lemma}

\begin{proof}
    Choose a valuation $V$ on $\E_1^{(k)}$ with $V(p) = \{k_1^1, \vec{2}_1^1\}$.
    The figure shows the case $k = 2$.

    \begin{center}
    \begin{tikzpicture}[x=1cm,y=1cm,font=\scriptsize]
        \node[draw=black,ellipse,minimum width=29mm,minimum height=10mm,inner sep=0pt] (k) at (0,0) {};
        \node[point] (a) at (-.65,0) {};
        \node[point] (b) at (.65,0) {};
        \node[point] (e) at (0,1.3) {};
        \draw[edge] (a) -- (e);
        \draw[edge] (b) -- (e);
        \draw[{Stealth[length=3pt]}-{Stealth[length=3pt]},semithick] (a) -- (b);
        \path[edge] (a) edge[loop left,min distance=5mm] (a);
        \path[edge] (b) edge[loop right,min distance=5mm] (b);
        \path[edge] (e) edge[loop above,min distance=5mm] (e);
        \node at (-1.45,.5) {$K_1$};
        \node at (-.65,-.67) {$k_1^0:\varnothing$};
        \node at (.65,-.67) {$k_1^1:\{p\}$};
        \node[right=5pt of e] {$\vec{2}_1^1:\{p\}$};
        \node at (0,-1) {$\E_1^{(2)}$};
    \end{tikzpicture}
\end{center}
    Since $k_1^1 R_1 k_1^0$ and $k_1^0 \notin V(p)$, we have $\E_1^{(k)}, V, k_1^1 \models p \wedge \neg\Box p$.
    Every $u \in K_1$ can reach $k_1^1$, so $\E_1^{(k)}, V, u \not\models \Box(p \to \Box p)$ and hence $\E_1^{(k)}, V, u \models H(p)$.
    The endpoint $\vec{2}_1^1$ satisfies $p$ and hence $H(p)$.
    Thus, $H(p)$ is true at every point of $\E_1^{(k)}$.
    In particular, $\E_1^{(k)}, V, k_1^0 \models \Box H(p) \wedge \neg p$, so $\E_1^{(k)}, V, k_1^0 \not\models G(p)$.
\end{proof}

This calculation uses only two facts about axis $1$. The formula $p$ takes both truth values on $K_1$ and is true at the endpoint $\vec{2}_1^1$.
The next lemma explains why these conditions suffice on any axis and what a failure of $G(\varphi)$ implies on an arbitrary finite reflexive and transitive frame.

\begin{lemma}\label{lem:grz}
    Let $\varphi\in\Lang$.
    \begin{enumerate}
        \item
        Let $\F=(W,R)$ be a finite reflexive and transitive frame, let $V$ be a valuation on $\F$, and let $x\in W$.
        If $\F,V,x\not\models G(\varphi)$, there is a cluster $C\subseteq R(x)$ satisfying $\varnothing\subsetneq C\cap\sem{\varphi}^{\F,V}\subsetneq C$.
        \item
        Let $n\ge1$, $k\ge2$, and $j\in\mathbb{N}_{n}$, and let $V$ be a valuation on $\E_n^{(k)}$.
        If $\varnothing\subsetneq K_j\cap\sem{\varphi}^{\E_n^{(k)},V}\subsetneq K_j$ and $\E_n^{(k)},V,\vec{2}_j^1\models\varphi$, then $\E_n^{(k)},V,u\not\models G(\varphi)$ for every $u\in K_j\setminus\sem{\varphi}^{\E_n^{(k)},V}$.
    \end{enumerate}
\end{lemma}

\begin{proof}
    \begin{enumerate}
        \item
        Suppose $\F, V, x \not\models G(\varphi)$, so $\F, V, x \models \Box H(\varphi)$ and $\F, V, x \not\models \varphi$.
        Since $\F$ is finite and $x \in R(x) \setminus \llbracket \varphi \rrbracket_{\F, V}$, we may choose $u \in R(x) \setminus \llbracket \varphi \rrbracket_{\F, V}$ such that $C_u$ is maximal with respect to $\preceq$ in $\{C_y \mid y \in R(x) \setminus \llbracket \varphi \rrbracket_{\F, V}\}$.
        Since $x R u$, we have $\F, V, u \models H(\varphi) \wedge \neg\varphi$, and hence $\F, V, u \not\models \Box(\varphi \to \Box\varphi)$.
        Choose $v \in R(u)$ and $w \in R(v)$ such that
        $$\F, V, v \models \varphi \wedge \neg\Box\varphi, \qquad \F, V, w \not\models \varphi.$$
        Since $x R u$, $u R v$, and $v R w$, transitivity gives $w \in R(x)$, so $w \in R(x) \setminus \llbracket \varphi \rrbracket_{\F, V}$.
        We have $C_u \preceq C_v \preceq C_w$, and the maximality of $C_u$ gives $C_w = C_u$.
        Thus, $C_v = C_u$ by antisymmetry.
        Since $u \in R(x)$ and $R$ is transitive, $C_u \subseteq R(x)$.
        Now $v \in C_u \cap \llbracket \varphi \rrbracket_{\F, V}$ and $u \in C_u \setminus \llbracket \varphi \rrbracket_{\F, V}$, so $\emptyset \subsetneq C_u \cap \llbracket \varphi \rrbracket_{\F, V} \subsetneq C_u$.\footnote{For a related use of maximal clusters, see Je\v{r}\'abek~\cite[Proposition~3]{Jerabek2004}.}

        \item
        Let $u\in K_j\setminus\sem{\varphi}^{\E_n^{(k)},V}$.
        Choose $v\in K_j\cap\sem{\varphi}^{\E_n^{(k)},V}$.
        Since $v R_n u$, we have $\E_n^{(k)},V,v\models\varphi\wedge\neg\Box\varphi$.
        Every $w\in K_j$ can reach $v$, so $\E_n^{(k)},V,w\not\models\Box(\varphi\to\Box\varphi)$ and hence $\E_n^{(k)},V,w\models H(\varphi)$.
        The endpoint $\vec{2}_j^1$ satisfies $\varphi$ by hypothesis and hence satisfies $H(\varphi)$.
        By Lemma~\ref{lem:axes}(4),
        $$R_n(u)=K_j\cup\{\vec{2}_j^1\}\subseteq\sem{H(\varphi)}^{\E_n^{(k)},V}.$$
        Thus, $\E_n^{(k)},V,u\models\Box H(\varphi)\wedge\neg\varphi$, so $\E_n^{(k)},V,u\not\models G(\varphi)$.
        \qedhere
    \end{enumerate}
\end{proof}

In $\E_n^{(1)}$ every cluster is a singleton.
This already distinguishes $\mathsf{E}_1$ from each of the other logics.

\begin{corollary}\label{lem:grzdifferent}
    For every $k\ge2$, $G(p)\in \mathsf{E}_1\setminus \mathsf{E}_k$.
\end{corollary}

\begin{proof}
    By Lemma~\ref{lem:grz}(1), $\E_n^{(1)}\models G(p)$ for every $n$.
    By Lemma~\ref{lem:grzdou}, $\E_1^{(k)}\not\models G(p)$ for every $k\ge2$.
\end{proof}

It remains to show that, for every $k \ge 1$, taking precisely the formulas of $\mathsf{E}_k$ to be necessary yields a proper truth assignment.
We turn to this task in the next section.

\section{The Candidate Assignments}\label{sec:proper}
For each $k \ge 1$, we shall extend a given propositional truth assignment by using $\mathsf{E}_k$ to decide which formulas are necessary.
The main task is to show that the resulting truth assignment satisfies McKinsey's condition.

\begin{theorem}[Main theorem]\label{thm:main}
    Every propositional truth assignment $v_0:\Prop\to\{0,1\}$ has infinitely many distinct proper extensions.
    More precisely, there are proper extensions $v_1,v_2,\ldots$ of $v_0$ such that
    $$\{\varphi\in\Lang\mid v_k(\Box\varphi)=1\}=\mathsf{E}_k\qquad(k\ge1),$$
    and these logics form the strictly descending chain $\mathsf{E}_1\supsetneq \mathsf{E}_2\supsetneq \mathsf{E}_3\supsetneq\cdots$.
\end{theorem}

\begin{proof}[Proof Outline]
    Fix $v_0$.
    For each $k \ge 1$, define $v_k : \mathcal{L} \to \{0, 1\}$ by recursion on formulas.
    Let $v_k(p) := v_0(p)$ for every $p \in \mathrm{Prop}$, use the Boolean clauses of Definition~2.2, and let
    $$v_k(\Box\varphi) = 1 \iff \varphi \in \mathsf{E}_k.$$
    This definition is noncircular because $\mathsf{E}_k$ has already been defined independently of $v_k$.\footnote{These assignments are meta-valuations in the sense of Bacon and Fine~\cite[Definition~4.6.4]{BaconFine2024}.}

    To show that $v_k$ is proper, we must prove that, for every $\varphi \in \mathcal{L}$,
    $$\varphi \in \mathsf{E}_k \iff v_k(\sigma\varphi) = 1 \text{ for every substitution } \sigma.$$
    \begin{description}
        \item[$(\Rightarrow)$]
        By Lemma~\ref{lem:validity}(2), $\varphi \in \mathsf{E}_k$ implies $\sigma\varphi \in \mathsf{E}_k$ for every substitution $\sigma$.
        Thus, it suffices to show that $v_k(\psi) = 1$ for every $\psi \in \mathsf{E}_k$.

        \item[$(\Leftarrow)$]
        If $\varphi \notin \mathsf{E}_k$, then $\varphi$ is false at some point of some $\E_n^{(k)}$ under a suitable valuation.
        From this countermodel we must construct a substitution $\sigma$ with $v_k(\sigma\varphi) = 0$.
    \end{description}

    We prove the forward implication in this section and the converse in Section~\ref{sec:representation}.
    In Section~\ref{sec:chain} we establish the strict inclusions $\mathsf{E}_1 \supsetneq \mathsf{E}_2 \supsetneq \cdots$.
    These strict inclusions imply that the logics $\mathsf{E}_k$ are pairwise distinct, and hence so are the extensions $v_k$.
\end{proof}

\subsection{Point-Generated Subframes}\label{sec:generated}

Fix $k \ge 1$ for the rest of this section.
If $\E_n^{(k)}, V, x \not\models \varphi$, we can make $x$ a root by restricting $\E_n^{(k)}$ to the subframe $\E_n^{(k)} \upharpoonright R_n(x)$ generated by $x$.
Restricting $V$ to $R_n(x)$ as well, Lemma~\ref{lem:validity}(1) gives $$\E_n^{(k)}, V, x \not\models \varphi \iff \E_n^{(k)} \upharpoonright R_n(x), V_{R_n(x)}, x \not\models \varphi.$$
To describe the subframe generated by $x$ up to isomorphism, observe that for every successor $y$ of $x$, any entry equal to $2$ in $\pi_n(x)$ remains $2$ in $\pi_n(y)$.
Since $\pi_n(x) \ne \vec{2}$, deleting these entries leaves a vector in $\{0, 1\}^m$ for some $m \ge 1$.
Each such vector determines a normal form as follows.

\begin{definition}[Normal forms for point-generated subframes]\label{def:target-cone}
    Let $m\ge1$ and $\vec{a}=(a_1,\ldots,a_m)\in\{0,1\}^m$.
    Define
    $$W_{\vec{a}}:=\{z\in W_m\mid\vec{a}\le\pi_m(z)\},\qquad\C_{\vec{a}}:=\E_m^{(k)}\upharpoonright W_{\vec{a}}.$$
    We call $\C_{\vec{a}}$ a \textit{normal form} for the point-generated subframes of the expanded frames.
    Let $R_{\vec{a}}$ denote its accessibility relation.
\end{definition}

If $r \in W_m$ satisfies $\pi_m(r) = \vec{a}$, then $R_m(r) = W_{\vec{a}}$, so $\mathfrak{C}_{\vec{a}}$ is the subframe of $\E_m^{(k)}$ generated by $r$.
Thus, all points with vector $\vec{a}$ generate the same subframe.
Normal forms are not unique. Permuting the entries of $\vec{a}$ yields an isomorphic subframe. For example, $\mathfrak{C}_{(0, 1)}$ and $\mathfrak{C}_{(1, 0)}$ are isomorphic.

\begin{example}\label{ex:cone-normal-form}
    Let $k=2$.
    The dashed outlines show two isomorphic subframes.
    \begin{itemize}
        \item
        On the left, every successor of $(0, 1, 2)$ in $\E_3^{(2)}$ has third entry $2$, shown in orange.
        Deleting this entry sends $(0, 1, 2)$ to $(0, 1)$ and each $k_1^b$ in $\E_3^{(2)}$ to $k_1^b$ in $\E_2^{(2)}$.
        \item
        On the right, $(0, 1)$ generates the subframe $\mathfrak{C}_{(0, 1)}$ of $\E_2^{(2)}$ with domain
        $$W_{(0, 1)} = \{(0, 1), (1, 1), (1, 2), (2, 1), k_1^0, k_1^1\}.$$
        The vector of the root has no entry equal to $2$, although the vectors of its successors may.
    \end{itemize}

    \begin{center}
    \begin{tikzpicture}[scale=.85,transform shape,font=\small,
        context edge/.style={-{Stealth[length=3pt]},semithick,draw=gray!65},
        selected boundary/.style={draw=diagramblue,dashed,semithick,rounded corners=5pt}
    ]
        \begin{scope}
            \draw[gray!45,rounded corners=5pt] (-3.2,-3.2) rectangle (3.35,3.95);
            \draw[selected boundary] (-2.9,-.4) rectangle (3,3.45);
            \node[cluster,minimum width=15mm,minimum height=7mm] (left-cluster) at (-1.2,1.15) {};
            \node[point,label={[label distance=3mm]right:{$(0,1,{\color{orange!85!black}2})$}}] (left-root) at (0,0) {};
            \node[point,label=right:{$(1,1,{\color{orange!85!black}2})$}] (left-middle) at (1.35,1.15) {};
            \node[point,label=above:{$(1,2,{\color{orange!85!black}2})$}] (left-end-one) at (-1.2,2.6) {};
            \node[point,label=above:{$(2,1,{\color{orange!85!black}2})$}] (left-end-two) at (1.35,2.6) {};
            \node[point,label={[label distance=5mm]left:$k_1^0$}] (left-zero) at (-1.48,1.15) {};
            \node[point,label={[label distance=5mm]right:$k_1^1$}] (left-one) at (-.92,1.15) {};
            \draw[edge] (left-root) -- (left-middle);
            \draw[edge] (left-root) -- (left-zero);
            \draw[edge] (left-root) -- (left-one);
            \draw[edge] (left-middle) -- (left-end-one);
            \draw[edge] (left-middle) -- (left-end-two);
            \draw[edge] (left-zero) -- (left-end-one);
            \draw[edge] (left-one) -- (left-end-one);
            \draw[{Stealth[length=3pt]}-{Stealth[length=3pt]},semithick] (left-zero) -- (left-one);
            \node[point,label=below:{$(0,0,0)$}] (left-global-root) at (0,-2.4) {};
            \node[point,label=below left:{$(0,0,1)$}] (left-context-one) at (-1.2,-1.6) {};
            \node[point,label=below right:{$(0,1,0)$}] (left-context-two) at (1.2,-1.6) {};
            \node[point,label={[label distance=3mm]right:{$(0,1,1)$}}] (left-context-three) at (0,-.8) {};
            \node[text=gray!65] (left-omitted) at (-2.25,-.8) {$\cdots$};
            \node[text=gray!65] (right-omitted) at (2.25,-.8) {$\cdots$};
            \draw[context edge] (left-global-root) -- (left-context-one);
            \draw[context edge] (left-global-root) -- (left-context-two);
            \draw[context edge] (left-context-one) -- (left-context-three);
            \draw[context edge] (left-context-two) -- (left-context-three);
            \draw[context edge] (left-context-three) -- (left-root);
            \draw[context edge] (left-context-one) -- (left-omitted);
            \draw[context edge] (left-context-two) -- (right-omitted);
            \node at (0,-3.65) {$\E_3^{(2)}$};
        \end{scope}
        \draw[edge,orange!85!black] (3.55,1.7) -- (4.45,1.7);
        \begin{scope}[xshift=8.7cm]
            \draw[gray!45,rounded corners=5pt] (-4.05,-3.2) rectangle (4.05,3.95);
            \draw[selected boundary] (-3.75,.35) -- (-2.55,-1.7) -- (-.75,-1.7) -- (-.75,-.5) -- (1.5,-.1) -- (1.5,1.35) -- (1.75,1.75) -- (1.75,3.6) -- (-3.75,3.6) -- cycle;
            \node[cluster,minimum width=15mm,minimum height=7mm] (right-cluster-one) at (-2.4,.9) {};
            \node[cluster,minimum width=15mm,minimum height=7mm] (right-cluster-two) at (2.4,.9) {};
            \node[point,label=below:{$(0,0)$}] (right-global-root) at (0,-2.4) {};
            \node[point,label=below left:{$(0,1)$}] (right-root) at (-1.2,-.9) {};
            \node[point,label=below right:{$(1,0)$}] (right-other) at (1.2,-.9) {};
            \node[point,label=right:{$(1,1)$}] (right-middle) at (0,.9) {};
            \node[point,label=above:{$(1,2)$}] (right-end-one) at (-1.2,2.8) {};
            \node[point,label=above:{$(2,1)$}] (right-end-two) at (1.2,2.8) {};
            \node[point] (right-one-zero) at (-2.68,.9) {};
            \node[point] (right-one-one) at (-2.12,.9) {};
            \node[point] (right-two-zero) at (2.12,.9) {};
            \node[point] (right-two-one) at (2.68,.9) {};
            \node[align=center,font=\scriptsize] at (-3.05,1.5) {$K_1$\\$(0,2)$};
            \node[anchor=east,inner sep=0pt] at (-2.9,.4) {$k_1^0$};
            \node[anchor=west,inner sep=0pt] at (-1.7,.4) {$k_1^1$};
            \node[text=diagramblue] at (-2.8,2.75) {$\C_{(0,1)}$};
            \node[align=center,font=\scriptsize] at (3.05,1.5) {$K_2$\\$(2,0)$};
            \draw[edge] (right-global-root) -- (right-root);
            \draw[edge] (right-global-root) -- (right-other);
            \draw[edge] (right-root) -- (right-middle);
            \draw[edge] (right-root) -- (right-one-zero);
            \draw[edge] (right-root) -- (right-one-one);
            \draw[edge] (right-other) -- (right-middle);
            \draw[edge] (right-other) -- (right-two-zero);
            \draw[edge] (right-other) -- (right-two-one);
            \draw[edge] (right-middle) -- (right-end-one);
            \draw[edge] (right-middle) -- (right-end-two);
            \draw[edge] (right-one-zero) -- (right-end-one);
            \draw[edge] (right-one-one) -- (right-end-one);
            \draw[edge] (right-two-zero) -- (right-end-two);
            \draw[edge] (right-two-one) -- (right-end-two);
            \draw[{Stealth[length=3pt]}-{Stealth[length=3pt]},semithick] (right-one-zero) -- (right-one-one);
            \draw[{Stealth[length=3pt]}-{Stealth[length=3pt]},semithick] (right-two-zero) -- (right-two-one);
            \node at (0,-3.65) {$\E_2^{(2)}$};
        \end{scope}
    \end{tikzpicture}
\end{center}
\end{example}
We verify that the same deletion works in general and determine when the resulting frame has more than one root.

\begin{lemma}\label{lem:cones}
    \begin{enumerate}
        \item
        For every $n \ge 1$, every point-generated subframe of $\E_n^{(k)}$ is isomorphic to some $\mathfrak{C}_{\vec{a}}$ with $1 \le m \le n$ and $\vec{a} \in \{0, 1\}^m$.
        \item
        For every $m \ge 1$ and $\vec{a} \in \{0, 1\}^m$, the roots of $\mathfrak{C}_{\vec{a}}$ are exactly the points $r \in W_{\vec{a}}$ with $\pi_m(r) = \vec{a}$.
        There is a unique root unless $k \ge 2$ and $\vec{a} = (0)$, in which case the roots are the $k$ points of $K_1$.
    \end{enumerate}
\end{lemma}

\begin{proof}
    \begin{enumerate}
        \item
        Let $x \in W_n$ and list the indices $i \in \mathbb{N}_n$ with $[\pi_n(x)]_i < 2$ as $i_1 < \dots < i_m$.
        Since $\pi_n(x) \ne \vec{2}$, we have $1 \le m \le n$.
        Let $\vec{a} := ([\pi_n(x)]_{i_1}, \dots, [\pi_n(x)]_{i_m}) \in \{0, 1\}^m$.
        For every $y \in R_n(x)$, since $\pi_n(x) \le \pi_n(y)$, every entry of $\pi_n(y)$ at a position outside $\{i_1, \dots, i_m\}$ is $2$.
        In particular, $\pi_n(y) = \vec{2}_r^0$ is possible only when $r = i_j$ for some $j \in \mathbb{N}_m$.
        
        Define $f : R_n(x) \to W_{\vec{a}}$ by
        $$f(y) := \begin{cases}
        k_j^b & \text{if } y = k_{i_j}^b,\\
        ([\pi_n(y)]_{i_1}, \dots, [\pi_n(y)]_{i_m}) & \text{otherwise.}
        \end{cases}$$
        Because all deleted entries of $\pi_n(y)$ are $2$, we have $\pi_n(y) = \vec{2}_{i_j}^0$ if and only if the shortened vector $([\pi_n(y)]_{i_1}, \dots, [\pi_n(y)]_{i_m})$ equals $\vec{2}_j^0$, and $\pi_n(y) \ne \vec{2}$ implies that the shortened vector is not $\vec{2}$.
        Thus, $f$ is well defined and satisfies $\pi_m(f(y)) = ([\pi_n(y)]_{i_1}, \dots, [\pi_n(y)]_{i_m})$ in both cases.
        Moreover, $f$ is a bijection from $R_n(x)$ onto $W_{\vec{a}}$, whose inverse inserts $2$ at each deleted position and sends $k_j^b$ back to $k_{i_j}^b$.
        Since every deleted entry of $\pi_n(y)$ and $\pi_n(z)$ is $2$,
        $$y R_n z \iff [\pi_n(y)]_{i_j} \le [\pi_n(z)]_{i_j} \text{ for every } j \in \mathbb{N}_m \iff \pi_m(f(y)) \le \pi_m(f(z)) \iff f(y) R_{\vec{a}} f(z).$$
        Hence $f$ is an isomorphism from $\E_n^{(k)} \upharpoonright R_n(x)$ onto $\mathfrak{C}_{\vec{a}}$.

        \item
        Let $r$ be a root of $\mathfrak{C}_{\vec{a}}$.
        Then $r$ must reach a point with vector $\vec{a}$, so $\pi_m(r) \le \vec{a}$.
        Since $\vec{a} \le \pi_m(z)$ for every $z \in W_{\vec{a}}$, we have $\pi_m(r) = \vec{a}$.
        Conversely, every point $r \in W_{\vec{a}}$ with $\pi_m(r) = \vec{a}$ reaches every point of $W_{\vec{a}}$ and is therefore a root.
        By Definition \ref{def:doubled}, more than one point of $W_m$ has vector $\vec{a}$ if and only if $k \ge 2$ and $\vec{a} = \vec{2}_j^0$ for some $j \in \mathbb{N}_m$.
        Since no entry of $\vec{a}$ is $2$, this occurs if and only if $k \ge 2$ and $\vec{a} = (0)$, in which case the roots are the $k$ points of $K_1$.
        \qedhere
    \end{enumerate}
\end{proof}

We shall need to place several smaller expanded frames inside one larger frame.
Each copy can be specified simply by choosing a nonempty set of positions and fixing all other entries to $2$.

\begin{corollary}\label{cor:copies}
    Let $n \ge 1$, let $\emptyset \ne I \subseteq \mathbb{N}_n$, and let $U := \{x \in W_n \mid [\pi_n(x)]_j = 2 \text{ for every } j \in \mathbb{N}_n \setminus I\}$.
    Then $\E_n^{(k)} \upharpoonright U$ is a point-generated subframe isomorphic to $\E_{|I|}^{(k)}$.
\end{corollary}

\begin{proof}
    Choose $r$ whose vector has entry $0$ on $I$ and $2$ elsewhere.
    Then $R_n(r)=U$.
    Deleting the entries outside $I$ as in Lemma~\ref{lem:cones}(1) gives $\C_{(0,\ldots,0)}=\E_{|I|}^{(k)}$.
\end{proof}

\subsection{Truth at a Common Root}\label{sec:pasting}

Our immediate goal is to show that $\varphi\in \mathsf{E}_k$ implies $v_k(\varphi)=1$.
We shall realize the values assigned by $v_k$ to any finite set of formulas at a single root.
If $\psi\in \mathsf{E}_k$, then $\Box\psi$ is true at every root under every valuation.
If $\psi\notin \mathsf{E}_k$, we must put a point falsifying $\psi$ among the successors of the root.
We can do this for several formulas at once by putting their countermodels in disjoint generated subframes.\footnote{This is the argument with disjoint copies in Bacon and Fine \parencite[Proposition~4.6.14]{BaconFine2024}.}

\begin{lemma}[Forward implication]\label{lem:sound}
    For every finite $\Gamma\subseteq\Lang$, there are $N\ge1$, a valuation $V$ on $\E_N^{(k)}$, and a root $o$ of $\E_N^{(k)}$ such that, for every $\varphi\in\Gamma$,
    $$\E_N^{(k)},V,o\models\varphi\iff v_k(\varphi)=1.$$
    In particular, $\varphi\in \mathsf{E}_k$ implies $v_k(\varphi)=1$, and $(\varphi\leftrightarrow\psi)\in \mathsf{E}_k$ implies $v_k(\varphi)=v_k(\psi)$.
\end{lemma}

\begin{proof}
    For $\varphi\in\Gamma$, let $\operatorname{Sub}(\varphi)$ be the set of subformulas of $\varphi$.
    Select $\Box\psi\in\operatorname{Sub}(\varphi)$ if it has an occurrence in $\varphi$ whose initial $\Box$ lies outside the scope of every other $\Box$.
    For example, in $\Box p\wedge\Box\Box q$ we select $\Box p$ and $\Box\Box q$, and omit $\Box q$.
    Across all $\varphi \in \Gamma$, list the distinct selected formulas for which $v_k(\Box\psi)=0$ as $\Box\psi_1,\ldots,\Box\psi_s$.
    Since $\psi_i\notin \mathsf{E}_k$, choose $n_i\ge1$, a valuation $V_i$ on $\E_{n_i}^{(k)}$, and $x_i\in W_{n_i}$ with $\E_{n_i}^{(k)},V_i,x_i\not\models\psi_i$.

    We reserve $n_i$ positions for each copy of $\E_{n_i}^{(k)}$ and one extra position to keep the root outside every copy.
    Let $N:=1+\sum_{i=1}^s n_i$ and choose pairwise disjoint $I_i\subseteq\mathbb{N}_{N}$ with $|I_i|=n_i$.
    Choose a root $o$ of $\E_N^{(k)}$ with $\pi_N(o)=(0,\ldots,0)$ and define
    $$U_i:=\{x\in W_N\mid[\pi_N(x)]_j=2\text{ for every }j\in\mathbb{N}_{N}\setminus I_i\}.$$
    By Corollary~\ref{cor:copies}, each $\E_N^{(k)}\upharpoonright U_i$ is a generated subframe isomorphic to $\E_{n_i}^{(k)}$.
    A point in two different $U_i$ would have vector $\vec{2}$, which is excluded; hence $U_1, \dots, U_s$ are pairwise disjoint.
    Moreover, $o\notin U_i$ since $I_i\ne\mathbb{N}_{N}$.

    Choose isomorphisms $f_i:\E_{n_i}^{(k)}\to\E_N^{(k)}\upharpoonright U_i$.
    On $U_i$ we copy the valuation $V_i$, and at $o$ we use $v_0$.
    More precisely, for each $p\in\Prop$, define
    $$V(p):=\begin{cases}
        \displaystyle\bigcup_{i=1}^s f_i[V_i(p)]\cup\{o\} & \text{if }v_0(p)=1,\\
        \displaystyle\bigcup_{i=1}^s f_i[V_i(p)] & \text{if }v_0(p)=0.
    \end{cases}$$
    If $s=0$, the union is empty and $N=1$.
    By disjointness, $V(p)\cap U_i=f_i[V_i(p)]$ for every $i$, and $o\in V(p)$ iff $v_0(p)=1$.

    Since $f_i$ is an isomorphism onto a generated subframe, Lemmas~\ref{lem:bounded} and~\ref{lem:validity}(1) give $\E_N^{(k)},V,f_i(x_i)\not\models\psi_i$.
    The root $o$ can reach $f_i(x_i)$, so $\E_N^{(k)},V,o\not\models\Box\psi_i$.
    On the other hand, if $\psi\in \mathsf{E}_k$, then $\E_N^{(k)},V\models\psi$, and hence $\E_N^{(k)}, V, o \models \Box\psi$.
    Thus, for every selected $\Box\psi$,
    $$\E_N^{(k)},V,o\models\Box\psi\iff\psi\in \mathsf{E}_k\iff v_k(\Box\psi)=1.$$
    Moreover, $\E_N^{(k)}, V, o \models p \iff v_k(p) = 1$ for every letter $p$.
    Each $\varphi\in\Gamma$ is a Boolean combination of letters and the selected formulas, so the Boolean clauses give the desired equivalence.

    Taking $\Gamma = \{\varphi\}$ proves that $\varphi \in \mathsf{E}_k$ implies $v_k(\varphi) = 1$, since $\varphi \in \mathsf{E}_k$ gives $\E_N^{(k)}, V, o \models \varphi$.
    Applying this implication to $\varphi \leftrightarrow \psi$ proves the last assertion.
\end{proof}

By Lemmas~\ref{lem:validity}(2) and~\ref{lem:sound}, for every substitution $\sigma$ we have
$$\varphi \in \mathsf{E}_k \implies \sigma\varphi \in \mathsf{E}_k \implies v_k(\sigma\varphi) = 1.$$
This proves the forward implication in the proof of Theorem~\ref{thm:main}.

\section{Substitutions from Countermodels}\label{sec:representation}
Fix $k \ge 1$.
For the converse, suppose that $\varphi \notin \mathsf{E}_k$.
We shall use a point at which $\varphi$ is false to find a substitution under which $v_k$ makes $\varphi$ false.

\begin{lemma}[Reverse implication]\label{lem:reverse}
    For every $\varphi \in \mathcal{L} \setminus \mathsf{E}_k$, there is a substitution $\sigma$ such that $v_k(\sigma\varphi) = 0$.
\end{lemma}

\begin{proof}[Proof Outline]
    Choose $n_0 \ge 1$, a valuation $V_0$ on $\E_{n_0}^{(k)}$, and $x \in W_{n_0}$ such that $\E_{n_0}^{(k)}, V_0, x \not\models \varphi$.
    If $k = 1$, Lemma~\ref{lem:positive-vectors} allows us to choose $x \in \2_{n_0}^+$.
    Indeed, any valuation on $\E_{n_0}^{(1)} \upharpoonright \2_{n_0}^+$ extends to $\E_{n_0}^{(1)}$ without changing truth at $x$.

    By Lemma~\ref{lem:cones}(1), there is an isomorphism $g$ from $\E_{n_0}^{(k)} \upharpoonright R_{n_0}(x)$ onto some normal form $\mathfrak{C}_{\vec{a}}$.
    For each letter $p$, let $V(p) := g[V_0(p) \cap R_{n_0}(x)]$.
    Thus, $p$ is true at $g(y)$ exactly when it was true at $y$.
    By Lemmas~\ref{lem:validity}(1) and~\ref{lem:bounded}, $\mathfrak{C}_{\vec{a}}, V, g(x) \not\models \varphi$.
    Here $g(x)$ is a root of $\mathfrak{C}_{\vec{a}}$, and if $k = 1$, deleting the entries equal to $2$ from $x$ leaves $\vec{a} = \vec{1}^m$.

    To turn this countermodel into a substitution, note that each letter $p$ is true on a particular subset $V(p)$ of $W_{\vec{a}}$.
    We shall characterize each subset of $W_{\vec{a}}$ by a formula in three steps.
    \begin{enumerate}
        \item
        For every $n \ge 1$ and every valuation $V'$ on $\E_n^{(k)}$, construct a bounded morphism $h$ from $\E_n^{(k)}$ to $\mathfrak{C}_{\vec{a}}$ (Definition~\ref{def:bounded}).
        In Subsections~\ref{sec:tests} and~\ref{sec:morphisms} we determine $h(y)$ by asking which formulas hold at $y$.
        \item
        In Subsection~\ref{sec:truth-sets}, construct a formula $\theta_U$ for each $U \subseteq W_{\vec{a}}$, independent of $n$ and $V'$, such that
        $$\E_n^{(k)}, V', y \models \theta_U \iff h(y) \in U$$
        for every $n \ge 1$, every valuation $V'$ on $\E_n^{(k)}$, and every $y \in W_n$.
        Substituting $\theta_{V(p)}$ for each letter $p$ will then preserve truth at corresponding points, first for letters and then for all subformulas of $\varphi$.
        \item
        In Subsection~\ref{sec:verification}, find a root $r$ of $\mathfrak{C}_{\vec{a}}$ such that $v_k(\theta_U) = 1$ if and only if $r \in U$.
        If necessary, interchange $g(x)$ and $r$ by an automorphism of $\mathfrak{C}_{\vec{a}}$ so that $\varphi$ is false at $r$.
    \end{enumerate}
    For $U = \llbracket \varphi \rrbracket_{\mathfrak{C}_{\vec{a}}, V}$ we will have $(\sigma\varphi \leftrightarrow \theta_U) \in \mathsf{E}_k$ and $r \notin U$.
    Hence, $v_k(\sigma\varphi) = v_k(\theta_U) = 0$ by Lemma~\ref{lem:sound}.
\end{proof}

\subsection{Endpoint Colors and Marked Axes}\label{sec:tests}

Fix the target $\mathfrak{C}_{\vec{a}}$, where $\vec{a} \in \{0, 1\}^m$ and $m \ge 1$.
Throughout the construction we take $\vec{a} = \vec{1}^m$ when $k = 1$.
We use $m$ colors, one for each entry of the vector of $h(x)$.
To determine that entry, we shall first ask whether $x$ can reach an endpoint of the corresponding color.
When $a_i = 0$, entry $i$ can be $0$, $1$, or $2$, so we shall also need to distinguish $0$ from $1$.

Let $\Gamma \subseteq \mathcal{L}$ be a finite set of formulas.
Choose $t \ge 0$ with $2^t \ge m$ and distinct letters $s_1, \dots, s_t$ not occurring in $\Gamma$.
For $\vec{b} = (b_1, \dots, b_t) \in \{0, 1\}^t$, let $\delta_{\vec{b}}$ be the conjunction containing $s_j$ if $b_j = 1$ and $\neg s_j$ if $b_j = 0$, for $1 \le j \le t$.
For example, $\delta_{(1,0)} = s_1 \wedge \neg s_2$.
An empty conjunction is $\top$.

Partition $\{0, 1\}^t$ into nonempty sets $A_1, \dots, A_m$ and define
$$\chi_i := \bigvee_{\vec{b} \in A_i} \delta_{\vec{b}} \qquad (i \in \mathbb{N}_m).$$
An assignment to $s_1, \dots, s_t$ satisfies precisely the conjunction describing it.
Since the sets $A_i$ form a partition, it satisfies exactly one $\chi_i$.
Since each $A_i$ is nonempty, every $\chi_i$ is satisfiable.
For $m = 1$ we may take $\chi_1 = \top$.

When $k \ge 2$, we also need to distinguish points within a cluster, so we construct formulas to assign each point one of $k$ labels.
Choose $\ell \ge 1$ with $2^\ell \ge k$ and distinct letters $q_1, \dots, q_\ell$ occurring neither in $\Gamma$ nor among $s_1, \dots, s_t$.
Repeating the construction of the $\chi_i$ with these letters yields formulas $\lambda_0, \dots, \lambda_{k-1}$.
For definiteness, choose the partition of $\{0, 1\}^\ell$ so that each of $\lambda_1, \dots, \lambda_{k-1}$ corresponds to a single vector and $\lambda_0$ corresponds to all remaining vectors.

Now fix $n \ge 1$ and a valuation $V'$ on $\E_n^{(k)}$.
The \textit{color} of endpoint $\vec{2}_j^1$, and of axis $j$, is the unique $c(j) \in \mathbb{N}_m$ such that $\E_n^{(k)}, V', \vec{2}_j^1 \models \chi_{c(j)}$.
When $k \ge 2$, we say that a point $x \in W_n$ has \textit{label} $b$ if $\E_n^{(k)}, V', x \models \lambda_b$, where $0 \le b < k$.
We call axis $j$ \textit{marked} if its endpoint $\vec{2}_j^1$ has label $0$ and all $k$ labels occur in $K_j$.

The table summarizes the formulas we shall use.
The last two rows are needed only for $k\ge2$.

\begin{center}
    \small
    \setlength{\tabcolsep}{.6em}
    \renewcommand{\arraystretch}{1.15}
    \begin{tabular}{@{}lll@{}}
        \toprule
        Formula & Definition & Use \\
        \midrule
        $H(\eta)$ & $\Box(\eta\to\Box\eta)\to\eta$ & Auxiliary formula for $G(\eta)$ \\
        $G(\eta)$ & $\Box H(\eta)\to\eta$ & Failure detects a cluster where $\eta$ varies \\
        \midrule
        $D_i$ & $\Diamond\Box\chi_i$ & Access to an endpoint of color $i$ \\
        $F_k$ & $\bigl(\Diamond\Box\lambda_0\wedge\bigwedge_{b=1}^{k-1}\Diamond\lambda_b\bigr)\to\neg\lambda_0$ & Varies on $K_j$ iff axis $j$ is marked \\
        $T_i$ & $\Diamond\neg G(D_i\wedge F_k)$ & Access to a marked axis of color $i$ \\
        \bottomrule
    \end{tabular}
\end{center}


\begin{lemma}\label{lem:endpoint-test}
    Let $k\ge1$, $x\in W_n$ and $i\in\mathbb{N}_{m}$.
    Then $\E_n^{(k)},V',x\models D_i$ iff $\vec{2}_j^1\in R_n(x)$ for some axis $j$ of color $i$.
\end{lemma}

\begin{proof}
    $(\Rightarrow)$
    Suppose $\E_n^{(k)},V',x\models D_i$.
    Choose $y\in R_n(x)$ satisfying $\Box\chi_i$.
    By Lemma~\ref{lem:axes}(4), there is $j\in\mathbb{N}_{n}$ with $yR_n\vec{2}_j^1$.
    Then $\vec{2}_j^1$ satisfies $\chi_i$, so $c(j)=i$.
    By transitivity, $xR_n\vec{2}_j^1$.

    $(\Leftarrow)$
    Suppose $x R_n \vec{2}_j^1$ for some axis $j$ of color $i$.
    Let $y := \vec{2}_j^1$.
    Since $y$ satisfies $\chi_i$ and $R_n(y) = \{y\}$, it satisfies $\Box\chi_i$.
    Since $y \in R_n(x)$, we have $\E_n^{(k)}, V', x \models D_i$.
\end{proof}

If $k = 1$, then $\vec{a} = \vec{1}^m$, and the tests $D_i$ suffice to determine $h(x)$.
For the rest of this subsection suppose $k \ge 2$.
In Example~\ref{ex:first-doubled-frames}, the orange points can reach the same endpoints but different clusters $K_j$.
Moreover, to map a cluster $K_j$ onto a $k$-point cluster of $\mathfrak{C}_{\vec{a}}$ using labels, we shall need all $k$ labels to occur in $K_j$.
We therefore want a formula that detects whether $x$ can reach a marked axis of color $i$.
It is not enough to ask whether $x$ has a successor of each label, since even on a single axis one label might occur only at the endpoint.

Consider the formula $F_k$ in the table.
At an endpoint the antecedent is false, since the endpoint can reach only itself and cannot have both label $0$ and label $1$. Hence, $F_k$ is true at every endpoint.
Now let $u \in K_j$.
By the argument of Lemma~\ref{lem:endpoint-test}, $\Diamond\Box\lambda_0$ holds at $u$ if and only if the endpoint $\vec{2}_j^1$ has label $0$.
In that case, since $R_n(u) = K_j \cup \{\vec{2}_j^1\}$ and the labels are mutually exclusive, every witness to $\Diamond\lambda_b$ with $b > 0$ must belong to $K_j$.
Finally, $\neg\lambda_0$ is false at $u$ if and only if $u$ itself has label $0$.
Thus, $F_k$ fails at $u$ precisely when axis $j$ is marked and $u$ itself supplies label $0$ inside $K_j$:
$$\E_n^{(k)}, V', u \not\models F_k \iff \text{axis } j \text{ is marked and } \E_n^{(k)}, V', u \models \lambda_0.$$
Because $k \ge 2$, a marked cluster $K_j$ contains both a point with label $0$ and a point with label $1$; hence $F_k$ takes both truth values on $K_j$ if and only if axis $j$ is marked.

The next example shows why it matters where label $0$ occurs.
\begin{example}\label{ex:marked-axis}
    Let $k = 3$ and consider $\E_2^{(3)}$.
    The two digits at each point give the values of $q_1, q_2$, in that order.
    Assignments $00$ and $11$ give label $0$, while $01$ and $10$ give labels $1$ and $2$, respectively.
    In each oval the points are $k_j^0, k_j^1, k_j^2$ from left to right.
    The table gives the values on axis $1$.

    \begin{center}
    \begin{minipage}[c]{.63\linewidth}
        \centering
        \resizebox{.9\linewidth}{!}{%
            \begin{tikzpicture}[x=1cm,y=.85cm,font=\scriptsize,
                frame arrow/.style={edge,draw=black!65},
                marked arrow/.style={edge,draw=diagramblue},
                truth label/.style={inner sep=1pt}
            ]
                \node[point] (root) at (0,0) {};
                \node[point] (a) at (-3.15,1.35) {};
                \node[point] (b) at (3.15,1.35) {};
                \node[point] (c) at (0,2.65) {};
                \node[cluster,minimum width=30mm,minimum height=12mm] (kone) at (-3.15,2.65) {};
                \node[cluster,draw=black!55,fill=black!3,minimum width=30mm,minimum height=12mm] (ktwo) at (3.15,2.65) {};
                \foreach \ovalname/\dx/\codepair in {kone/-8/00,kone/0/01,kone/8/10,ktwo/-8/01,ktwo/0/01,ktwo/8/10}{
                    \node[point] at ([xshift=\dx mm,yshift=-1.8mm]\ovalname.center) {};
                    \node[truth label] at ([xshift=\dx mm,yshift=1.5mm]\ovalname.center) {$\codepair$};
                }
                \node[point] (eone) at (-3.15,4.4) {};
                \node[point] (etwo) at (3.15,4.4) {};
                \draw[frame arrow] (root) -- (a);
                \draw[frame arrow] (root) -- (b);
                \draw[frame arrow] (a) -- (kone);
                \draw[frame arrow] (a) -- (c);
                \draw[frame arrow] (b) -- (ktwo);
                \draw[frame arrow] (b) -- (c);
                \draw[frame arrow] (c) -- (eone);
                \draw[frame arrow] (c) -- (etwo);
                \draw[marked arrow] (kone) -- (eone);
                \draw[frame arrow] (ktwo) -- (etwo);
                \node[truth label,below=4pt of root] {$(0,0):00$};
                \node[truth label,left=5pt of a] {$(0,1):00$};
                \node[truth label,right=5pt of b] {$(1,0):00$};
                \node[truth label,below=10pt of c] {$(1,1):00$};
                \node[truth label,above=5pt of eone] {$\vec{2}_1^1:11$};
                \node[truth label,above=5pt of etwo] {$\vec{2}_2^1:11$};
                \node[truth label,left=4pt of kone] {$K_1$};
                \node[truth label,right=4pt of ktwo] {$K_2$};
                \node[font=\small,below=16pt of root] {$\E_2^{(3)}$};
            \end{tikzpicture}%
        }
    \end{minipage}\hfill
    \begin{minipage}[c]{.34\linewidth}
        \centering
        \small
        \setlength{\tabcolsep}{3pt}
        \renewcommand{\arraystretch}{1.12}
        \begin{tabular}{@{}lcccc@{}}
            \toprule
            Point & Label & $F_3$ & $H(F_3)$ & $G(F_3)$ \\
            \midrule
            $k_1^0$ & $0$ & $0$ & $1$ & $0$ \\
            $k_1^1$ & $1$ & $1$ & $1$ & $1$ \\
            $k_1^2$ & $2$ & $1$ & $1$ & $1$ \\
            $\vec{2}_1^1$ & $0$ & $1$ & $1$ & $1$ \\
            \bottomrule
        \end{tabular}
    \end{minipage}
\end{center}

    Each point of $K_1$ or $K_2$ can reach a point of each label.
    In $K_1$ all three labels occur, so $F_3$ is false at $k_1^0$ and true at the other points of axis $1$.
    Hence, $\E_2^{(3)}, V', k_1^0 \not\models G(F_3)$ by Lemma~\ref{lem:grz}(2).
    On axis $2$ only the endpoint has label $0$, so $F_3$ and $G(F_3)$ are true throughout that axis.
\end{example}

On a marked axis, $F_k$ takes both truth values on $K_j$ and is true at the endpoint, so Lemma~\ref{lem:grz}(2) makes $G(F_k)$ false at a point of $K_j$.
To restrict this test to axes of color $i$, we apply $G$ to $D_i \wedge F_k$ instead of $F_k$.
The formula $T_i$ asks whether such a failure is accessible from $x$.

\begin{lemma}\label{lem:detectors}
    Let $k\ge2$, $x\in W_n$ and $i\in\mathbb{N}_{m}$.
    Then $\E_n^{(k)},V',x\models T_i$ iff $K_j\subseteq R_n(x)$ for some marked axis $j$ of color $i$.
\end{lemma}

\begin{proof}
    By Lemma~\ref{lem:endpoint-test}, $D_i$ is true at a point of axis $j$ exactly when $c(j) = i$, since $\vec{2}_j^1$ is the only endpoint it can reach.
    Hence, $D_i \wedge F_k$ takes both truth values on $K_j$ exactly when axis $j$ is marked and has color $i$.
    In that case the conjunction is also true at $\vec{2}_j^1$.

    $(\Rightarrow)$
    Suppose $\E_n^{(k)},V',x\models T_i$.
    Choose $y\in R_n(x)$ falsifying $G(D_i\wedge F_k)$.
    By Lemmas~\ref{lem:grz}(1) and~\ref{lem:axes}(1), there is a cluster $K_j\subseteq R_n(y)$ on which $D_i\wedge F_k$ takes both truth values.
    Then axis $j$ is marked and has color $i$.
    By transitivity, $K_j\subseteq R_n(x)$.

    $(\Leftarrow)$
    Suppose $K_j\subseteq R_n(x)$ for a marked axis $j$ of color $i$.
    By Lemma~\ref{lem:grz}(2), choose $y\in K_j$ falsifying $G(D_i\wedge F_k)$.
    Since $y\in R_n(x)$, we have $\E_n^{(k)},V',x\models T_i$.
\end{proof}

Since $K_j \subseteq R_n(x)$ implies $\vec{2}_j^1 \in R_n(x)$, Lemmas~\ref{lem:endpoint-test} and~\ref{lem:detectors} show that $\E_n^{(k)}, V', x \models T_i \to D_i$ for every valuation $V'$ on $\E_n^{(k)}$ and every $x \in W_n$; that is, $\E_n^{(k)} \models T_i \to D_i$.

\subsection{Bounded Morphisms}\label{sec:morphisms}

We now construct the map $h$ in the proof outline of Lemma~\ref{lem:reverse}.
We first determine the vector of $h(x)$.
If several points have this vector, we use the label of $x$ to choose one of them.

Fix $n \ge 1$ and a valuation $V'$ on $\E_n^{(k)}$.
Recall that $\vec{a} = \vec{1}^m$ when $k = 1$.
For $x\in W_n$, define the entries of $\rho(x):=(\rho_1(x),\ldots,\rho_m(x))$ by
$$\rho_i(x):=\begin{cases}
    0 & \text{if }\E_n^{(k)},V',x\models B_i,\\
    1 & \text{if }\E_n^{(k)},V',x\models D_i\wedge\neg B_i,\\
    2 & \text{if }\E_n^{(k)},V',x\not\models D_i,
\end{cases}\qquad\text{where}\qquad B_i:=\begin{cases}
    T_i & \text{if }a_i=0,\\
    \bot & \text{if }a_i=1.
\end{cases}$$
The restriction $B_i=\bot$ for $a_i=1$ ensures that $\rho_i(x)\ge a_i$.
In particular, when $k=1$ we have $B_i=\bot$ for every $i$.
Since $\E_n^{(k)}\models B_i\to D_i$, exactly one case applies.
By Lemmas~\ref{lem:axes}(4) and~\ref{lem:endpoint-test}, $x$ satisfies some $D_i$, so $\rho(x)\ne\vec{2}$.
Thus, $\rho(x) \in \2_m$ and $\vec{a} \le \rho(x)$.

Define $h:W_n\to W_{\vec{a}}$ by requiring $\pi_m(h(x))=\rho(x)$.
This uniquely determines $h(x)$ unless $k \ge 2$ and $\rho(x) = \vec{2}_i^0$ for some $i$.
In that case $a_i = 0$ (so $k_i^b \in W_{\vec{a}}$), and we let $h(x) := k_i^b$ for the unique $b$ such that $\E_n^{(k)}, V', x \models \lambda_b$.

\begin{theorem}\label{thm:morphism}
    Let $k,m\ge1$ and $\vec{a}\in\{0,1\}^m$, with $\vec{a}=\vec{1}^m$ if $k=1$.
    \begin{enumerate}
        \item
        For every $n\ge1$ and every valuation $V'$ on $\E_n^{(k)}$, the map $h$ is a bounded morphism from $\E_n^{(k)}$ to $\C_{\vec{a}}$.
        \item
        There is a valuation on $\E_m^{(k)}$ for which $h(z)=z$ for every $z\in W_{\vec{a}}$.
    \end{enumerate}
\end{theorem}

\begin{proof}
    \begin{enumerate}
        \item
        We prove $h[R_n(x)]=R_{\vec{a}}(h(x))$ for each $x\in W_n$.

        $(\subseteq)$
        Let $y\in R_n(x)$.
        Since $R_n(y) \subseteq R_n(x)$ and each $D_i$ and $T_i$ begins with $\Diamond$, every test $D_i$ or $B_i$ that holds at $y$ also holds at $x$.
        Thus, $\rho(x) \le \rho(y)$, so $h(x) R_{\vec{a}} h(y)$.

        $(\supseteq)$
        Let $z\in R_{\vec{a}}(h(x))$ and $\vec{w}:=\pi_m(z)$.
        Then $\vec{a}\le\rho(x)\le\vec{w}$.
        We shall choose one axis of $\E_n^{(k)}$ for each $i$ with $w_i<2$.

        If $w_i = 0$, then $a_i = \rho_i(x) = 0$, so $B_i = T_i$ and $x$ satisfies $T_i$.
        By Lemma~\ref{lem:detectors}, choose a marked axis $j_i$ of color $i$ with $K_{j_i} \subseteq R_n(x)$.
        If $w_i = 1$, then $\rho_i(x) \le 1$, so $x$ satisfies $D_i$.
        By Lemma~\ref{lem:endpoint-test}, choose an axis $j_i$ of color $i$ with $\vec{2}_{j_i}^1 \in R_n(x)$.
        In either case $[\pi_n(x)]_{j_i} \le w_i$ by Lemma~\ref{lem:axes}(3).

        The indices $j_i$ are distinct since $c(j_i) = i$.
        Define $\vec{u} \in \{0, 1, 2\}^n$ by $u_{j_i} := w_i$ for each $i$ with $w_i < 2$, and $u_j := 2$ at all other positions.
        Since $\vec{w} \ne \vec{2}$, we have $\vec{u} \in \2_n$.
        Any point $y \in W_n$ with $\pi_n(y) = \vec{u}$ satisfies $\pi_n(x) \le \vec{u}$ and therefore belongs to $R_n(x)$.

        At any such point $y$, the accessible endpoints have exactly the colors $i$ with $w_i < 2$.
        The clusters $K_j$ accessible from $y$ are precisely the $K_{j_i}$ with $w_i = 0$, and each corresponding axis is marked.
        Hence, $D_i$ holds at $y$ if and only if $w_i < 2$, and $B_i$ holds at $y$ if and only if $w_i = 0$ (since $w_i = 0$ implies $a_i = 0$ and $B_i = T_i$).
        Thus, $\pi_m(h(y)) = \rho(y) = \vec{w}$.

        If $\vec{w}$ represents just one point, take $y$ to be any point with $\pi_n(y) = \vec{u}$; then $y \in R_n(x)$ and $h(y) = z$.
        Otherwise, $k \ge 2$, $\vec{w} = \vec{2}_i^0$, $z = k_i^b$ for some $i$ and $b$, and $\vec{u} = \vec{2}_{j_i}^0$.
        Since axis $j_i$ is marked, we may choose $y \in K_{j_i}$ with label $b$.
        Then $y \in R_n(x)$ and $h(y) = z$, as required.

        \item
        On $\E_m^{(k)}$, give endpoint $\vec{2}_i^1$ color $i$ for each $i$.
        If $k \ge 2$, also give each endpoint label $0$ and each $k_i^b$ label $b$.
        These choices are possible because the color and label formulas use disjoint sets of letters and each is satisfiable.

        For $z \in W_{\vec{a}}$, $D_i$ holds at $z$ if and only if $[\pi_m(z)]_i < 2$.
        If $a_i = 0$, then $k \ge 2$ and axis $i$ is marked, so $B_i$ holds at $z$ if and only if $[\pi_m(z)]_i = 0$.
        If $a_i = 1$, both sides of this last equivalence are false (since $B_i = \bot$ and $[\pi_m(z)]_i \ge a_i = 1$).
        Thus, $\rho(z) = \pi_m(z)$.
        The choice of labels gives $h(k_i^b) = k_i^b$ whenever $k_i^b \in W_{\vec{a}}$.
        Hence, $h(z) = z$ throughout $W_{\vec{a}}$.
        \qedhere
    \end{enumerate}
\end{proof}

The following example illustrates the choice of $y$ in the proof of the inclusion $R_{\vec{a}}(h(x))\subseteq h[R_n(x)]$.

\begin{example}\label{ex:lift}
    Let $k=2$, $\vec{a}=(0,1)$, $\lambda_0=\neg q$, and $\lambda_1=q$.
    On $\E_3^{(2)}$, give the endpoints $\vec{2}_1^1,\vec{2}_2^1,\vec{2}_3^1$ colors $1,1,2$, respectively, and let $V'(q)=\{k_2^1\}$.
    Then axis $2$ is the only marked axis.
    For the target $\C_{(0,1)}$ in Example~\ref{ex:cone-normal-form}, the point $x=(0,0,1)$ has $h(x)=(0,1)$.
    \begin{itemize}
        \item
        For $z=k_1^0$, the target vector is $(0,2)$, so choose the marked axis $2$ of color $1$.
        The point $k_2^0$ has vector $(2,0,2)$ and makes $q$ false, so $h(k_2^0)=k_1^0$.
        \item
        For $z=(1,1)$, choose indices $1$ and $3$ for colors $1$ and $2$, respectively.
        This gives the point $(1,2,1)$, with $h((1,2,1))=(1,1)$.
    \end{itemize}
    The following figure shows these two successors of $x$ and their images.

    \begin{center}
    \begin{tikzpicture}[x=1cm,y=.85cm,every node/.style={align=center}]
        \node (s) at (-3.5,0) {$(0,0,1)$};
        \node (s2) at (-5.2,2.15) {$k_2^0$};
        \node (s3) at (-1.8,2.15) {$(1,2,1)$};
        \draw[edge] (s) -- (s2);
        \draw[edge] (s) -- (s3);
        \node (t) at (2.2,0) {$(0,1)$};
        \node (t2) at (.65,2.15) {$k_1^0$};
        \node (t3) at (3.75,2.15) {$(1,1)$};
        \draw[edge] (t) -- (t2);
        \draw[edge] (t) -- (t3);
        \draw[edge,highlight] (s.east) -- node[above] {$h$} (t.west);
        \node at (-3.5,-.65) {$\E_3^{(2)}$};
        \node at (2.2,-.65) {$\C_{(0,1)}$};
    \end{tikzpicture}
\end{center}
\end{example}

\subsection{Formulas for Truth Sets}\label{sec:truth-sets}

To choose a formula to substitute for a letter $p$, we need a formula true at $x$ precisely when $p$ is true at $h(x)$.
We first describe the vector of $h(x)$, then the point itself, and finally membership in an arbitrary subset of $W_{\vec{a}}$.

For $\vec{w}\in\2_m$ with $\vec{a}\le\vec{w}$, let
$$\beta_{\vec{w}}:=\bigwedge_{w_i=0}B_i\wedge\bigwedge_{w_i=1}(D_i\wedge\neg B_i)\wedge\bigwedge_{w_i=2}\neg D_i.$$
An empty conjunction is $\top$.
For a point of $K_i$ we must specify its label as well.
For $z\in W_{\vec{a}}$ and $U\subseteq W_{\vec{a}}$, define
$$\theta_z:=\begin{cases}
    \beta_{\pi_m(z)} & \text{if }z\in\2_m,\\
    \beta_{\vec{2}_i^0}\wedge\lambda_b & \text{if }z=k_i^b,
\end{cases}\qquad\theta_U:=\bigvee_{z\in U}\theta_z.$$
Here $\theta_\varnothing:=\bot$.
The second case occurs only if $a_i=0$, and hence only if $k\ge2$.

Fix $n \ge 1$ and a valuation $V'$ on $\E_n^{(k)}$, and let $h$ be the map of Theorem~\ref{thm:morphism}.
By the definition of $\rho$, $\E_n^{(k)},V',x\models\beta_{\vec{w}}$ iff $\pi_m(h(x))=\vec{w}$.
If $\vec{w}=\vec{2}_i^0$, the label of $x$ determines which point of $K_i$ is $h(x)$.
Thus, $\E_n^{(k)},V',x\models\theta_z$ iff $h(x)=z$, and
$$\E_n^{(k)},V',x\models\theta_U\iff\exists z\in U\,(h(x)=z)\iff h(x)\in U.$$
In Example~\ref{ex:lift}, for instance, $\theta_{\{k_1^0\}}$ is equivalent to $T_1\wedge\neg D_2\wedge\neg q$.

We can now substitute $\theta_{V(p)}$ for $p$.
The same substitution works for all the formulas in $\Gamma$.

\begin{lemma}\label{lem:transfer}
    Let $V$ be a valuation on $\C_{\vec{a}}$, let $\Gamma\subseteq\Lang$ be finite, and choose the auxiliary letters as in Subsection~\ref{sec:tests}.
    Define $\sigma(p):=\theta_{V(p)}$ for each letter $p$ occurring in $\Gamma$, and let $\sigma$ fix all other letters.
    For each $\psi\in\Gamma$, let $U:=\sem{\psi}^{\C_{\vec{a}},V}$.
    Then for every $n\ge1$ and every valuation $V'$ on $\E_n^{(k)}$,
    $$\sem{\sigma\psi}^{\E_n^{(k)},V'}=h^{-1}(U)=\sem{\theta_U}^{\E_n^{(k)},V'},$$
    where $h$ is the map of Theorem~\ref{thm:morphism} for $V'$.
    In particular, $(\sigma\psi\leftrightarrow\theta_U)\in \mathsf{E}_k$, and $\sigma\psi\in \mathsf{E}_k$ iff $U=W_{\vec{a}}$.
\end{lemma}

\begin{proof}
    Fix $n \ge 1$ and a valuation $V'$ on $\E_n^{(k)}$, and define a valuation $(V')^\sigma$ on $\E_n^{(k)}$ by $(V')^\sigma(p) := \llbracket \sigma p \rrbracket_{\E_n^{(k)}, V'}$.
    For each letter $p$ occurring in $\Gamma$,
    $$(V')^\sigma(p)=\sem{\theta_{V(p)}}^{\E_n^{(k)},V'}=h^{-1}(V(p)).$$
    Since $h$ is a bounded morphism, for every $\psi\in\Gamma$ we have
    \begin{align*}
        \sem{\sigma\psi}^{\E_n^{(k)},V'}
            &=\sem{\psi}^{\E_n^{(k)},(V')^\sigma} &&\text{by the proof of Lemma~\ref{lem:validity}(2)}\\
            &=h^{-1}(\sem{\psi}^{\C_{\vec{a}},V}) &&\text{by Lemma~\ref{lem:bounded}}\\
            &=\sem{\theta_U}^{\E_n^{(k)},V'}.
    \end{align*}
    The equivalence of $\sigma\psi$ and $\theta_U$ therefore belongs to $\mathsf{E}_k$.

    If $U = W_{\vec{a}}$, then $h^{-1}(U) = W_n$ for every $n \ge 1$ and every valuation $V'$, so $\sigma\psi \in \mathsf{E}_k$.
    Otherwise, choose $z\in W_{\vec{a}}\setminus U$.
    By Theorem~\ref{thm:morphism}(2), there is a valuation on $\E_m^{(k)}$ for which $h(z) = z$.
    Under this valuation, $z \notin h^{-1}(U)$, so $\sigma\psi$ is false at $z$ and hence $\sigma\psi \notin \mathsf{E}_k$.
\end{proof}

\subsection{Verifying the Substitution Condition}\label{sec:verification}

Given a formula $\varphi$ and a valuation $V$ on $\mathfrak{C}_{\vec{a}}$, let $\sigma$ be the substitution of Lemma~\ref{lem:transfer} for $\Gamma = \{\varphi\}$, and let $U := \llbracket \varphi \rrbracket^{\mathfrak{C}_{\vec{a}}, V}$.
By Lemmas~\ref{lem:transfer} and~\ref{lem:sound}, $v_k(\sigma\varphi)=v_k(\theta_U)$.
It remains to see which sets $U$ make $\theta_U$ true under $v_k$.
We shall find that this depends only on whether $U$ contains a certain root.

\begin{lemma}\label{lem:root}
    Let $r$ be the unique root of $\C_{\vec{a}}$ if there is one.
    Otherwise, let $r:=k_1^b$, where $b$ is the unique index for which the values assigned by $v_0$ satisfy $\lambda_b$.
    For every $U\subseteq W_{\vec{a}}$,
    $$v_k(\theta_U)=1\iff r\in U.$$
\end{lemma}

\begin{proof}
    By the definition of $v_k$,
    $$v_k(\Diamond\eta)=1\iff\neg\eta\notin \mathsf{E}_k.$$
    Thus, to prove $v_k(\Diamond\eta)=1$, it suffices to make $\eta$ true at one point of some $\E_n^{(k)}$.

    For each $i$, we can give the endpoint of $\E_1^{(k)}$ color $i$, since $\chi_i$ is satisfiable.
    The endpoint then satisfies $\Box\chi_i$, so $v_k(D_i) = 1$.
    If $a_i = 0$, then $k \ge 2$ and $B_i = T_i$.
    Since the color and label letters are disjoint, we can also give the same endpoint label $0$ and give each $k_1^b$ label $b$.
    Axis $1$ is then marked and has color $i$, so $T_i$ holds at $k_1^0$ by Lemma~\ref{lem:detectors}.
    Thus some point satisfies $\neg G(D_i \wedge F_k)$, and hence $v_k(B_i) = v_k(T_i) = 1$.
    If $a_i = 1$, then $B_i = \bot$, so $v_k(B_i) = 0$.
    We have therefore proved that $v_k(D_i) = 1$ and that $v_k(B_i) = 1$ iff $a_i = 0$.
    The valuations used for different $i$ need not be the same.

    It follows from the Boolean clauses that $v_k(\beta_{\vec{w}}) = 1$ iff $\vec{w} = \vec{a}$. By Lemma~\ref{lem:cones}(2), the points with vector $\vec{a}$ are the roots of $\mathfrak{C}_{\vec{a}}$.
    If there is a unique root $r$, then $r \in \2_m$ and $\theta_r = \beta_{\vec{a}}$.
    Otherwise, the roots form $K_1$, and for each $k_1^b \in K_1$ we have $\theta_{k_1^b} = \beta_{\vec{a}} \wedge \lambda_b$.
    Since each $\lambda_b$ is Boolean, $v_k(\lambda_b) = 1$ iff the values assigned by $v_0$ satisfy $\lambda_b$.
    In either case, $v_k(\theta_z) = 1$ iff $z = r$.
    Taking the disjunction over $z \in U$ proves the assertion.
\end{proof}

\begin{proof}[Proof of Lemma~\ref{lem:reverse}]
    Let $\varphi \notin \mathsf{E}_k$.
    As in the proof outline, choose a valuation $V$ on $\mathfrak{C}_{\vec{a}}$ and a root $u$ with $\mathfrak{C}_{\vec{a}}, V, u \not\models \varphi$.
    Choose the auxiliary letters for $\Gamma = \{\varphi\}$, and let $r$ be the root specified in Lemma~\ref{lem:root}.

    If $u \neq r$, then $\pi_m(u) = \pi_m(r)$.
    The permutation $f$ interchanging $u$ and $r$ and fixing all other points is therefore an automorphism.
    Replacing $V(p)$ by $f[V(p)]$ for every $p$ makes $\varphi$ false at $r$ by Lemma~\ref{lem:bounded}.
    For this choice of $V$, let $U := \llbracket \varphi \rrbracket^{\mathfrak{C}_{\vec{a}}, V}$, so $r \notin U$.

    For the substitution $\sigma$ of Lemma~\ref{lem:transfer}, we now have
    \begin{align*}
        v_k(\sigma\varphi)
            &=v_k(\theta_U) &&\text{by Lemmas~\ref{lem:transfer} and~\ref{lem:sound}}\\
            &=0 &&\text{by Lemma~\ref{lem:root}}.\qedhere
    \end{align*}
\end{proof}

Combining the forward implication of Subsection~\ref{sec:pasting} with Lemma~\ref{lem:reverse}, we obtain
$$v_k(\Box\varphi)=1\iff\varphi\in \mathsf{E}_k\iff v_k(\sigma\varphi)=1\text{ for every substitution }\sigma.$$
Hence, $v_k$ is a proper extension of $v_0$ for every $k\ge1$.

The next example illustrates the construction on $G(p)$, showing how a true formula can become false under substitution.

\begin{example}[Substituting for $p$ in $G(p)$]\label{prop:counterinstance}
    Let $k=2$ and let $v_0$ make every letter true.
    Choose a letter $q\ne p$ and let $\lambda_0=\neg q$ and $\lambda_1=q$.
    Then $v_2(G(p))=1$ since $v_2(p)=1$.
    For the countermodel on $\C_{(0)}=\E_1^{(2)}$, choose $V$ with $V(p)=\{k_1^0,\vec{2}_1^1\}$.
    By Lemma~\ref{lem:grz}(2), $\E_1^{(2)},V,k_1^1\not\models G(p)$.
    The point $k_1^1$ is the root selected by $v_0(q)=1$.

    Let $\chi_1 = \top$, so $D_1$ is true at every point of each $\E_n^{(2)}$.
    Since $a_1 = 0$, the formula $\theta_{V(p)}$ is equivalent on every $\E_n^{(2)}$ to $\neg T_1 \vee (T_1 \wedge \neg q)$, and hence to $\neg T_1 \vee \neg q$.
    Because $D_1$ is valid on every $\E_n^{(2)}$, the formula $\neg T_1$ is equivalent on every $\E_n^{(2)}$ to $\Box G(F_2)$.
    Thus, $\theta_{V(p)}$ is equivalent on every $\E_n^{(2)}$ to $P(q) := \Box G(F_2) \vee \neg q$.
    The proof of Lemma~\ref{lem:reverse} gives $v_2(G(\theta_{V(p)})) = 0$.
    Since $(G(P(q)) \leftrightarrow G(\theta_{V(p)})) \in \mathsf{E}_2$, Lemma~\ref{lem:sound} gives $v_2(G(P(q)))=0$.
\end{example}

\section{The Descending Chain}\label{sec:chain}
We have proved that each $v_k$ is proper.
To distinguish these assignments, we return to the formula $F_k$ of Subsection~\ref{sec:tests}.
With $k+1$ labels the same test can detect a cluster of size $k+1$ that no frame $\E_n^{(k)}$ contains.

\begin{lemma}\label{lem:chain}
    For every $k\ge1$, $\mathsf{E}_{k+1}\subsetneq \mathsf{E}_k$.
    In fact, $G(F_{k+1})\in \mathsf{E}_k\setminus \mathsf{E}_{k+1}$.
\end{lemma}

\begin{proof}
    Fix $n\ge1$.
    Map $\E_n^{(k+1)}$ onto $\E_n^{(k)}$ by sending $k_j^k$ to $k_j^0$ for every $j$ and fixing all other points.
    Let $f$ denote this map and $R'$ and $R$ the respective relations.
    The map preserves vectors, and every target point has a preimage with the same vector.
    Since accessibility depends only on the vectors, $f[R'(x)]=R(f(x))$ for every $x$.
    By Lemma~\ref{lem:bounded},
    $$\Log(\E_n^{(k+1)})\subseteq\Log(\E_n^{(k)}).$$
    Intersecting over $n$ gives $\mathsf{E}_{k+1}\subseteq \mathsf{E}_k$.

    Now form $F_{k+1}$ with the labels $0,\ldots,k$.
    Suppose that $F_{k+1}$ is false at some $u \in K_j$ under a valuation on $\E_n^{(k)}$.
    Then $u$ has label $0$, and $\Diamond\Box\lambda_0$ forces the endpoint of axis $j$ to have label $0$ as well.
    Hence, the witnesses to $\Diamond\lambda_1, \dots, \Diamond\lambda_k$ must be $k$ distinct points of $K_j$ other than $u$.
    This contradicts $|K_j| = k$.
    Thus, $F_{k+1}$ is true throughout every $K_j$.
    All other clusters are singletons by Lemma~\ref{lem:axes}(1), so Lemma~\ref{lem:grz}(1) gives $G(F_{k+1})\in \mathsf{E}_k$.

    In $\E_1^{(k+1)}$, give $k_1^b$ label $b$ for $0 \le b \le k$ and give the endpoint label $0$.
    Then $F_{k+1}$ is false only at $k_1^0$.
    By Lemma~\ref{lem:grz}(2), $G(F_{k+1})$ is false there as well.
    Hence, $G(F_{k+1})\notin \mathsf{E}_{k+1}$.
\end{proof}

\begin{proof}[Proof of Theorem~\ref{thm:main}]
    By Subsections~\ref{sec:pasting} and~\ref{sec:verification}, every $v_k$ is a proper extension of $v_0$.
    Lemma~\ref{lem:chain} gives $\mathsf{E}_1 \supsetneq \mathsf{E}_2 \supsetneq \mathsf{E}_3 \supsetneq \cdots$.
    In particular, for any $1 \le k < \ell$,
    $$
    v_k(\Box G(F_{k+1})) = 1, \qquad v_\ell(\Box G(F_{k+1})) = 0.
    $$
    Thus, the extensions are pairwise distinct.
\end{proof}

When $v_0(p) = 1$ for every letter $p$, this yields infinitely many proper assignments making all letters true.
This answers Friedman's Problem 42 and disproves the uniqueness conjecture of Bacon and Fine.

To distinguish $\mathsf{E}_k$ from $\mathsf{E}_\ell$ for $\ell > k$, the proof of Lemma~\ref{lem:chain} uses enough letters to give $k + 1$ points different labels.
No smaller number suffices, however large $\ell$ may be.

Let $\operatorname{Var}(\varphi)$ denote the set of propositional letters occurring in $\varphi$.

\begin{corollary}\label{cor:letter-bound}
    Fix $v_0$ and let $1\le k<\ell$.
    Then
    $$\min\{|\operatorname{Var}(\varphi)|\mid\varphi\in \mathsf{E}_k\setminus \mathsf{E}_\ell\}=\lceil\log_2(k+1)\rceil.$$
    The least number of letters in a formula on which $v_k$ and $v_\ell$ disagree is also $\lceil\log_2(k+1)\rceil$.
\end{corollary}

\begin{proof}
    Let $r:=\lceil\log_2(k+1)\rceil$.
    Since $2^r\ge k+1$, we can form $\lambda_0,\ldots,\lambda_k$ using only $q_1,\ldots,q_r$.
    By Lemma~\ref{lem:chain}, $G(F_{k+1})\in \mathsf{E}_k\setminus \mathsf{E}_\ell$.
    This proves the upper bound.

    Conversely, suppose $P:=\operatorname{Var}(\varphi)$ has fewer than $r$ elements and $\varphi\notin \mathsf{E}_\ell$.
    Choose $n$, $V'$, and $x$ with $\E_n^{(\ell)},V',x\not\models\varphi$.
    On each cluster $K_j$ of size $\ell$, the map
    $$y\longmapsto\{p\in P\mid y\in V'(p)\}$$
    takes at most $2^{|P|}\le k$ values.
    First group the points according to these values.
    Since $\ell\ge k$, we can split groups until we have exactly $k$ nonempty groups.
    Within each group the points still agree on every letter in $P$.

    Map the $k$ groups in each $K_j$ onto the $k$ points of the corresponding cluster in $\E_n^{(k)}$, one group to each point.
    Fix all points outside these clusters.
    As in Lemma~\ref{lem:chain}, the resulting map $f$ is a surjective bounded morphism.
    Let $V(p):=f[V'(p)]$ for each letter $p$.
    By the choice of the groups, $f^{-1}(V(p))=V'(p)$ for every $p\in P$.
    Lemma~\ref{lem:bounded} now gives $\E_n^{(k)},V,f(x)\not\models\varphi$.
    Hence, $\varphi\notin \mathsf{E}_k$, proving the lower bound.

    Finally, $\Box G(F_{k+1})$ distinguishes $v_k$ from $v_\ell$ using at most $r$ letters.
    For a formula with fewer than $r$ letters, the two assignments agree on the letters by definition and on every subformula $\Box\psi$, because $\psi$ also has fewer than $r$ letters and therefore $\psi \in \mathsf{E}_k$ iff $\psi \in \mathsf{E}_\ell$.
    The Boolean clauses give agreement on the whole formula.
\end{proof}

For example, no formula in one letter distinguishes $v_2$ from $v_3$.
The two letters $q_1, q_2$ of Example~\ref{ex:marked-axis} suffice, since $v_2(\Box G(F_3))=1$ and $v_3(\Box G(F_3))=0$.

We conclude by applying Theorem~\ref{thm:main} to Bevan's operation on modal logics \parencite[\S1.4]{Bevan2025}.
For a modal logic $L$, an \textit{$L$-valuation} is a map $v : \mathcal{L} \to \{0, 1\}$ satisfying the Boolean clauses of Definition~\ref{def:proper} together with $v(\Box\varphi) = 1 \iff \varphi \in L$.
The \textit{meta-logic} $\mathfrak{L}(L)$ consists of the formulas $\varphi$ such that $v(\sigma\varphi) = 1$ for every $L$-valuation $v$ and every substitution $\sigma$.
Bevan~\parencite[Theorem~3]{Bevan2025} proved that $L$ is a fixed point of $\mathfrak{L}$ iff every $L$-valuation is proper.

\begin{corollary}\label{cor:fixed-points}
    For every $k\ge1$, $\mathfrak{L}(\mathsf{E}_k)=\mathsf{E}_k$.
    Hence, $\mathfrak{L}$ has an infinite strictly descending chain of fixed points.
\end{corollary}

\begin{proof}
    Let $v$ be any $\mathsf{E}_k$-valuation and let $v_0 := v \upharpoonright \mathrm{Prop}$.
    The extension $v_k$ of $v_0$ in Theorem~\ref{thm:main} agrees with $v$ on every letter and every formula of the form $\Box\varphi$.
    Since both satisfy the Boolean clauses, $v = v_k$.
    Thus, every $\mathsf{E}_k$-valuation is proper, and Bevan's theorem applies.
\end{proof}

\printbibliography
\end{document}